%% file: main.tex
\pdfoutput=1
\documentclass[11pt]{amsart}
\usepackage[margin=1.2in]{geometry}
\usepackage{amsmath,amssymb,amsthm,mathtools}
\usepackage{booktabs,tikz}
\usetikzlibrary{arrows.meta,positioning}
\usepackage[colorlinks=true,linkcolor=blue,citecolor=blue,urlcolor=blue]{hyperref}
\newtheorem{theorem}{Theorem}[section]
\newtheorem{proposition}[theorem]{Proposition}
\newtheorem{lemma}[theorem]{Lemma}
\newcommand{\OO}{\mathcal O}
\newcommand{\QQ}{\mathbb Q}
\newcommand{\ZZ}{\mathbb Z}
\newcommand{\CC}{\mathbb C}
\newcommand{\A}{\mathbb A}
\newcommand{\kk}{\mathbb K}
\newcommand{\eps}{\varepsilon}

\newcommand{\diag}{\operatorname{diag}}
\newcommand{\ev}{\operatorname{ev}}
\newcommand{\rk}{\operatorname{rk}}
\newcommand{\Pic}{\operatorname{Pic}}
\newcommand{\Tot}{\operatorname{Tot}}
\newcommand{\End}{\operatorname{End}}
\newcommand{\Icur}{\mathcal I^{\rm loc}}
\newcommand{\Ipl}{\mathcal I^{\rm pl}}
\newcommand{\sym}{\operatorname{Sym}}

\newcommand{\trp}{t_2}
\newcommand{\laa}{\lambda_{-1}}
\newcommand{\cw}{\mathfrak c}
\newcommand{\fl}{\mathsf P}
\newcommand{\gl}{\mathfrak{gl}}
\hypersetup{pdftitle={Circle exchange for stable pairs on balanced local curves},
pdfauthor={Bernd Johannes Wuebben},pdfsubject={Family stable-pair indices and toroidal slope factorization},
pdfkeywords={Stable pairs, local curves, Picard varieties, equivariant K-theory, quantum toroidal algebra}}
\title[Circle exchange for stable pairs]{Circle exchange for stable pairs\\ on balanced local curves}
\author{Bernd Johannes Wuebben}
\date{November 28, 2026\\This version: January 3, 2027}
\begin{document}
\raggedbottom
\input{abstract}
\maketitle
\input{introduction}
\input{normalization}
\input{boxes}
\input{boundary}
\input{family}
\input{descent}
\input{algebra}
\input{transport}
\input{interval}
\input{down}
\input{compact}
\input{axis}

\input{references}
\end{document}

%% file: abstract.tex
\begin{abstract}
We prove a symmetry of stable-pair indices that exchanges the Euler
characteristic grading with a circle weight. Let $C$ be a smooth projective
complex curve of genus $g\ge1$ and let $L$ vary in
$B=\operatorname{Pic}^{g-1}(C)$. Give $L\oplus K_C L^{-1}$ and $\mathcal
O_C^{\oplus2}$ fibre weights $(t,\kappa/t)$ and $(q,\kappa^{-1}/q)$,
respectively. Their total spaces are the fixed loci of the $q$- and
$t$-circles in a common Calabi--Yau fivefold. In every curve degree $m\ge1$,
we compare weight $t^k$ at Euler characteristic $j$ on the first threefold
with weight $q^j$ at Euler characteristic $k-m(g-1)$ on the second. The
counting monomials are $(-q)^j$ and $(-t)^k$, respectively. We fix
determinant twists for the ordered normal lines and multiply both
Nekrasov--Okounkov indices by $\kappa^{m(g-1)/2}$. Their Laurent expansions
at $q=t=0$ agree coefficientwise in $K^0(B)[\kappa^{\pm1}]$, where $K^0$
denotes integral algebraic $K$-theory. In genus two a coefficient of rank
zero detects the theta divisor. After localization in $\kappa$, the identity
holds separately for each Young diagram describing the generic thickening of
$C$. Using the slope factorization of the quantum toroidal $R$-matrix, we
construct one change of basis that intertwines the operators for horizontal
and downward steps along every diagram boundary.
\end{abstract}

%% file: introduction.tex
\section{Introduction}

For a fixed curve class, the Euler characteristic of the sheaf in a stable pair labels the moduli space in which the pair is counted. A torus action on that space gives a different grading, by the weights in its equivariant index. We compare two threefolds over the same curve.
After a shift on the product threefold, the moduli label for each becomes a weight in the index of the other.

Consider the fixed pairs contributing to one coefficient in degree one. Take a curve of genus two
and let $L$ vary among its line bundles of degree one. On the total
space of $L\oplus K_C L^{-1}$ take a sheaf $F$ with $\chi(F)=-1$. The section has no zero.
On $C\times\A^2$ take $\chi(F)=0$. The section vanishes at a point free to move on $C$.
How can the first contribution account for the moving point?
And where can the second, on a constant threefold, see $L$?

\subsection{Two circles}
Let $C$ be a smooth projective complex curve of genus $g\ge1$. Write $K=K_C$, $b=g-1$ and $B=\Pic^b(C)$. Choose a point of $C$ and let $L$ be the Poincar\'e line bundle on $C\times B$, rigidified there. Write $M=KL^{-1}$ and $c=\kappa^{-1}$.
A character before a line denotes the action on its points, so
functions linear on $tL$ have character $t^{-1}$.

The two ordered
planes and their sum are
\begin{equation}\label{five}
 N_X=tL\oplus(\kappa/t)M,\qquad N_{X'}=q\OO\oplus(c/q)\OO,\qquad
 Z=\Tot_{C\times B}(N_X\oplus N_{X'}).
\end{equation}
The product of their determinants is $K$ with trivial character.
Thus the torus preserves the volume form of the fivefold over
each point of $B$. A circle means a one-dimensional algebraic torus.
\begin{center}
\begin{tikzpicture}[>=Stealth,every node/.style={font=\small,align=center}]
\node (z) at (0,0) {$Z$};
\node (l) at (-3.5,-1.45) {$X=Z^{\CC_q^\times}=\Tot_C(L\oplus M)$\\[3pt]normal plane $N_{X'}$};
\node (r) at (3.5,-1.45) {$X'=Z^{\CC_t^\times}=C\times\A^2$\\[3pt]normal plane $N_X$};
\draw[->] (z) -- node[above,sloped]{rotate $N_{X'}$} (l);
\draw[->] (z) -- node[above,sloped]{rotate $N_X$} (r);
\end{tikzpicture}
\end{center}
Both summands of $N_X$ have degree $b$. This is the balance
condition. The opposite weights of the $t$-circle on them also
occur in the local factors of the compact product formula recalled
in \S\ref{sec:compact}. The product of the two characters for the full torus is $\kappa$. We keep it free.

A stable pair consists of a pure one-dimensional sheaf $F$ of
proper support and a section with zero-dimensional cokernel \cite{pt}.
Let $m\ge1$ be the degree over $C$. The direct image $E$ of $F$
on $C$ is a vector bundle of rank $m$. Since
$\chi(F)=\deg E-mb$, the coefficient of $q^jt^k$ has the following interpretation.
\[
\begin{array}{c|cc|cc}
 &\chi(F)&\deg E&\text{counting monomial}&\text{index weight}\\ \hline
 X &j&j+mb&(-q)^j&t^k\\
 X'&k-mb&k&(-t)^k&q^j .
\end{array}
\]
Write $\Icur_m,\Ipl_m$ for the resulting generating series of
equivariant pushforwards to $B$ of the modified virtual structure
sheaves. The modification uses the two ordered normal lines of
the fixed threefold in $Z$, as specified in \eqref{pol}--\eqref{rot}.
On the moduli space the circle in the last column ($t$ on $X$,
$q$ on $X'$) has fixed locus proper over $B$.
We compute the push there by virtual localization (\S\ref{sec:family}).
Thus each weight in the table specifies a coefficient of a virtual index.
In each row we expand in the indicated index variable at zero,
retaining the volume character. Put $\sigma^2=\kappa$ and
$D_m=bm(m+1)/2$.

\begin{theorem}\label{family}
For every $m\ge1$ the two indices satisfy
\[
       \sigma^{mb}\Icur_m=\sigma^{mb}\Ipl_m
       \quad\text{in}\quad q^{-D_m}K^0(B)[\kappa^{\pm1}][[q,t]] .
\]
Here $K^0(B)$ is the integral Grothendieck ring of algebraic vector bundles. After localization in the volume character, the equality holds separately for each partition of $m$.
\end{theorem}

In the genus-two example take $m=1$ and $(j,k)=(-1,1)$.
The two degrees in the table are zero and one. On $X'$ the normal
plane in \eqref{five} contributes the line $L|_u$ at the moving
point $u$ after the determinant factors cancel. Integrating over $u$
gives the same complex $A=R\pi_*L$ that describes one deformation
direction of the unmarked pair on $X$, where $\pi:C\times B\to B$.
The common coefficient is
\[
              [q^{-1}t]\,\sigma\Icur_1=(\kappa^{-1}-1)[A].
\]
Every fiber of $A$ has Euler characteristic zero, but its determinant
is $\OO_B(-\Theta)$ for the theta divisor $\Theta$. Thus neither
numerical indices on individual fibers nor the specialization
$\kappa=1$ could reveal this coefficient. We compute it on each
threefold in \S\ref{sec:point}.

Nekrasov and Okounkov proposed interpreting the Euler characteristic
variable as the character of the circle fixing the threefold
\cite[\S1 and Def.~3.1]{no}. Holmes and Schuler conjectured independence
of the choice of circle, allowing analytic continuation in the
counting parameter, identification of equivariant variables and
possible restrictions of the curve variables
\cite[Conj.~1.7 and Rem.~1.9]{hs}. For the two circles above we
obtain a coefficientwise identity in a common expansion. The
Laurent polynomial dependence permits specialization at any
invertible value of $\kappa$, in particular at $\kappa=1$,
after summing over partitions.

Earlier work established the equality at $\kappa=1$, its first variation there, and all coefficients with $0\le k\le3$ at free $\kappa$ in every curve degree \cite{w0,w1,w2}. The reduction from the family index to the disk comparison already applies in every bidegree \cite[Prop.~7.1]{w1}. Theorem~\ref{family} removes the bound on $k$.

\subsection{The identity on a disk}
Over the generic point of $C$ the support of a pair fixed by the full fiber torus is a monomial thickening of $C$ in the two fiber directions. Its transverse section is described by a Young diagram $\lambda$ of size $m$. At finitely many points the pair differs from this generic model. On a formal disk the modification is specified by a reverse plane partition, a filling of $\lambda$ by nonnegative integers weakly increasing along rows and columns. The sum of its entries is the length of the modification. We remove the leading monomial of the unmodified diagram.
The empty filling still contributes a product over the hooks.
Summing the deformation weights of all fillings gives the disk series $A_{\lambda;c,s}(x,y)$ of \eqref{disk}. Here $x$ counts the length, $y$ records a fiber weight, and $c=\kappa^{-1}$. The remaining parameter is determined by $sc=p$, the cotangent character of the disk. Thus exchanging $s$ and $c$ leaves the disk character fixed.

\begin{theorem}\label{local}
For every Young diagram $\lambda$,
\[
       A_{\lambda;c,s}(x,y)=A_{\lambda;s,c}(y,x)
                     \quad\text{in }\QQ(s,c)[[x,y]] .
\]
\end{theorem}

For a single box the series splits as a product of a series in $x$ and a series in $y$. Two boxes in a row already show why the general identity is different. The coefficient of $xy^2$ on the left comes from the unique filling $(0,1)$ of size one. On the right it receives contributions from the two fillings $(0,2)$ and $(1,1)$ of size two. For instance at $(s,c)=(3/4,2)$ the equality is
$-8/5=2/5-2$ (\S\ref{sec:rowexample}).

\subsection{Why the same diagram suffices}

The two fillings on the right have different diagonal slices.
What they have in common with the filling on the left is the
boundary of the diagram. For two boxes in a row it consists of
two horizontal steps and one downward step. Write $HHD$ for this word.

For a general diagram read its southeast boundary in the same
way. The successive diagonals of a filling give interlacing
partitions. Its deformation weight also couples diagonals that
are far apart. In \S\ref{sec:boundary} we use the Macdonald
Cauchy identity to record these interactions in a second partition.
Each step now has a matrix indexed by pairs of partitions. With
$e_0$ denoting the pair of empty partitions, the sum for the
two-box row is $e_0^{\mathsf T}HHD e_0$.

Write $H',D'$ for the exchanged matrices, with the two labels
interchanged. Suppose a
single change of basis $S$ satisfies $HS=SH'$ and $DS=SD'$.
Then
\[
          HHD S=HH S D'=H S H'D'=S H'H'D'.
\]
If $S$ fixes both $e_0$ and $e_0^{\mathsf T}$, the two sums agree.
The argument works for every word. Theorem~\ref{simultaneous}
gives such an $S$ with the bounds needed for these infinite matrices.

With Theorem~\ref{simultaneous} in hand we can return to $C$
in \S\ref{sec:family}. How can a fiber weight give a divisor?
On $X$ the lengths of the fillings give one divisor. Expanding
the moving Euler factors gives symmetric powers of cohomology
on $C$, hence a second divisor, as in the moving-point example.
On $X'$ the roles are reversed.

Contributions multiply over disjoint disks. When a point of one
divisor meets a point of the other, the restriction of a difference supported
on the diagonal acquires the factor $1-p$ from its conormal line.
We can cancel this factor while $p$ is still a character.
We therefore compare all multiplicities on the stack of divisors
with changes of coordinate and frame before pulling back to the
symmetric powers of $C$ (\S\ref{sec:collision} onwards). The comparison uses localization in
$\kappa$ for each diagram. The sums over diagrams already have
integral Laurent polynomial coefficients by localization for the
circle alone, and the map to the localized ring is injective.

\subsection*{Finding the change of basis}
There are only finitely many pairs of partitions of any given
total size. It is tempting to change basis separately for each
size. This would preserve the sum for $HHD$ even if we prescribed
both intermediate sizes. In \S\ref{sec:projected} we prescribe
sizes two and one. At the same $(s,c)=(3/4,2)$ the coefficient of $xy^2$
in this restricted sum is $1/2$ on one side and zero on the other. Thus the change of basis must mix sizes.

We begin in \S\ref{sec:torus} with the two ways to distribute
a single box between the two partitions. The resulting two-by-two
matrix suggests a substitution on a pair of polynomial generators.
After removing the grading factors we find that the matrix differs
from the identity by rank one. The binomial theorem then reduces the
calculation on arbitrary powers to passing one multiplication and
one derivative through a matrix (\S\ref{sec:powers}).

The two generators may have unequal degrees $d,a$. For instance,
replace $x,y$ by $\varepsilon x,\varepsilon y$. The image of a
degree-one generator can then contain a generator of degree two
at order zero, but the reverse coefficient is divisible by
$\varepsilon$.
The slope factorization of the quantum toroidal $R$-matrix
\cite{negr} orders these substitutions by $a/d$. There is no next
ratio. We split the product at a rational slope and form an
intermediate matrix from the two parts. On rows and columns of
total size at most $n$, this matrix stays constant across any
interval containing no $a/d$ with $1\le a,d\le n$
(Lemma~\ref{gap}). For the substitutions themselves we must
also bound the cost of leaving this range and returning. Together
these bounds reduce the horizontal identity at any given precision
to finitely many slopes.
Reversing a strip changes its
weight, so in \S\ref{sec:down} we take an adjoint with a shift
of the variables to obtain the downward step with the same $S$.

\subsection*{Relation to earlier work}
Okounkov relates the local-curve comparison to twisted quasimaps to the Hilbert scheme of points in the plane \cite[\S\S5.5.1--5.5.3]{ok}. In those terms, Theorem~\ref{local} exchanges a K\"ahler variable and an equivariant variable in a formal series at each fixed point. Koroteev and Zeitlin establish the corresponding self-duality of the quantum $K$-ring \cite[Thm.~7.6]{kz}. Crew, Dorey and Zhang identify the bare one-legged stable-pair vertex with an ADHM vortex sum \cite[(3.24)]{cdz}, and Botta and Dinkins compare analytic vertex functions for finite type $A$ bow varieties by means of elliptic stable envelopes \cite[Thm.~1.1]{bd}. The identity proved here compares individual formal coefficients at the same Young diagram, in the normalization of \eqref{disk}.

\subsection*{Acknowledgements}
The author thanks John Pardon for helpful discussions on curve counting.
In preparing this manuscript, the author used LLMs for literature exploration, editorial and coding assistance, and as adversarial readers.

%% file: normalization.tex
\section{The two indices in degree one}\label{sec:lines}

To compare an empty divisor with a moving point we need to know
which line to integrate over the point. This determines the choice of
square root even on the constant family.

\subsection{The ordered lines in every degree}
Write $\pi$ for projection off the curve, also after base change to a moduli space of pairs. Projection of the support of a pair to the curve is proper and affine, hence finite. The direct image $E$ of the pure sheaf is torsion free on the smooth curve and has rank $m$. In flat families it is a vector bundle. Put $\mathcal D(E)=\det R\pi_*E$, $M=K/L$ (the slash denotes tensoring by the inverse line), and $c=\kappa^{-1}$. We suppress constant lines with trivial character. The index is the equivariant push to $B$ of the virtual structure sheaf with the following determinant and counting monomial. We use the obstruction theory relative to $B$.

Temporarily let $N$ denote the plane bundle of the threefold being
counted. The section and its dual, followed by the endomorphisms
of the sheaf, give the virtual tangent
\[
 R\pi_*\big(E+(\det N) E^\vee-\laa(N)\End E\big).
\]
Indeed the Koszul resolution of the relative diagonal in the two
fiber coordinates gives $1-N+\det N$ on the endomorphism term.
The trace-free pair complex removes the scalar term. We use the
ordering in \eqref{five} and the modified sheaf of \cite{no} with
the roots of \cite[Lem.~2.1]{w1}.

On the local curve the polarization and the two factors are
\begin{equation}\label{pol}
 \begin{split}
 P&=R\pi_*\big(E-(1-tL)\End E\big),\qquad T^{\rm vir}=P-\kappa P^\vee,\\
 &\hspace{14mm} \sigma^{j+\rk P}(\det P)^{-1},\qquad (-q)^j .
 \end{split}
\end{equation}
On the product use $k=\deg E$, so $\chi(E)=k-mb$. The corresponding expressions are
\begin{equation}\label{rot}
 \begin{split}
 T^{\rm vir}&=R\pi_*\big(E+cE^\vee-(1-q)(1-c/q)\End E\big),\\
 &\hspace{5mm} c^{k+mb/2}\mathcal D(E)^{-1}
         \langle\det E,L/K\rangle,\qquad (-t)^k .
 \end{split}
\end{equation}
Angular brackets denote the Deligne pairing on $C$. In \eqref{pol} curve duality pairs the two halves because the product of the two normal lines is $\kappa K$. The square root of the virtual canonical line is $\sigma^{\rk P}/\det P$, and the ordered external lines in the modified sheaf of \cite{no} supply $\sigma^j$. In \eqref{rot} the endomorphism term has trivial determinant. To check the remaining root, for a line $H$ use
\[
 \mathcal D(EH)/\mathcal D(E)
 =\big(\mathcal D(H)/\mathcal D(\OO)\big)^m\langle\det E,H\rangle .
\]
Here is a verification over a base. For $H=\OO(D)$ with $D$
a relative effective divisor, take determinants in the sequence
for $E\subset E(D)$. The quotient contributes the determinant of
the push of $\OO(D)|_D$ to the $m$th power times the norm of $\det E|_D$.
This is the displayed formula since the latter norm is
$\langle\det E,\OO(D)\rangle$. Applying the calculation to $E(-D)$
gives subtraction of $D$. For a line from the base use the projection
formula and $\chi(E)-m\chi(\OO)=\deg E$. In general twist $H$ by a
large fixed divisor on $C$ and pull back to the projective bundle
of lines in the space of sections of the twist. The universal section
expresses the pullback of $H$ as a difference of two divisors up to
a line from the base. Pullback on Picard groups is injective here
by the projection formula. This proves the identity.

 The underlying square of the root is
$\mathcal D(EL)/(\mathcal D(EM)\mathcal D(E)\mathcal D(E^\vee))$.
Relative duality identifies $\mathcal D(E^\vee)$ with $\mathcal D(EK)$ and $\mathcal D(M)$ with $\mathcal D(L)$. The displayed expression in \eqref{rot} chooses its root in the family, with character exponent $(\chi(EM)-\chi(E^\vee))/2$. Squaring a line alone would leave a possible two-torsion ambiguity.
Our choice is part of the definition of the indices.

There are two useful checks. By Riemann--Roch $\rk P=j+m^2b$ and
$(\chi(EM)-\chi(E^\vee))/2=k+mb/2$. Thus after multiplication
by $\sigma^{mb}$ the two factors, including the counting signs, are
\[
 (-q)^j\kappa^{j+D_m}(\det P)^{-1},\qquad
 (-t)^k c^k\mathcal D(E)^{-1}\langle\det E,L/K\rangle .
\]
All powers of $\kappa$ are integral. Moreover, at a single point $u$
the pairing $\langle\OO(u),L/K\rangle$ is $(L/K)|_u$. This is
where the index of the constant plane first sees $L$.

\subsection{The empty divisor and the moving point}\label{sec:point}

Take $g=2$, $m=1$, $(j,k)=(-1,1)$. Put $A=R\pi_*L$,
$U=R\Gamma(C,\OO)$, so $\rk A=0$, $\rk U=-1$. In the chamber of
positive powers of $z$, we will use the identity
(with $\lambda_z$ denoting total exterior power)
\[
 \frac{1}{\lambda_{-1}((zF)^\vee)}
   =\frac{(-z)^{\rk F}\det F}{\lambda_{-z}(F)}.
\]
This follows on a line by multiplying numerator and denominator by
$-zF$, and then by multiplicativity. We call this operation reflection.
We use fixed loci for the internal circle as in \S\ref{sec:family}.
In degree one the sheaf is the direct image of a line on the graph
of a section of the plane bundle. An invariant graph is the zero
section. Its pair is thus specified by the divisor of a section of
that line.

\smallskip\noindent\emph{On the local curve.} The section of $E=\OO$ has empty divisor.
Here $P=tA$. The inverse determinant cancels that supplied by reflection,
and the Serre dual term gives the numerator in
\[
        (-q)^{-1}\frac{\lambda_{-ct}(A)}{\lambda_{-t}(A)}.
\]
The quotient has linear term $(1-c)[A]$. The desired coefficient
of the normalized series is $(c-1)[A]$.

\smallskip\noindent\emph{On the product.} Now $E=\OO(u)$ varies on $C$. The $q$-fixed
tangent is $T_C-c\OO$ on $C$, by subtracting $\OO$ from $\OO(u)$ and from
$\OO(-u)$ in the two section terms. The obstruction contributes
$1-c^{-1}$. The moving part is $qU+(c/q)U$. The first factor of its
inverse Euler starts with $-q^{-1}\det U$, the second with $1$.
Since $\mathcal D(E)=\det U\otimes K_u^{-1}$, the product at this weight is
\[
 \underbrace{(-c)}_{\text{count and twist}}\,
 \underbrace{(-\det U)}_{\text{translation}}\,
 \underbrace{(\det U)^{-1} K_u(L/K)_u}_{\text{two lines}}\,
 (1-c^{-1})=(c-1)L_u.
\]
Pushing to $B$ gives the same answer.

\medskip
By Riemann--Roch the rank of $A$ is zero. Its determinant of cohomology is $\OO_B(-\Theta)$, where $\Theta$ is the divisor of line bundles of degree $g-1$ admitting a nonzero section. Indeed, the differential in a local two-term presentation of $A$ is a square matrix whose determinant defines $\Theta$. Thus the family index detects the theta class in a coefficient whose rank vanishes on every fiber.

In genus two, off $\Theta$ both cohomology groups vanish. On
$\Theta$ the line has one section up to scalar, since two independent
sections would give a map of degree one to $\mathbb P^1$. Its first
cohomology has dimension one as well. The coefficient of $c$ in
$(c-1)[A]$ remembers $[A]$ on $B$. Specializing $\kappa=1$ annihilates
this term. Omitting the ordered modification on the product would
lose the dependence on $L$ even before specialization.

\subsection{All divisors in degree one}\label{sec:degreeone}

The same calculation on symmetric powers gives both normalized
series for any $g\ge1$. With $A=R\pi_*L$ and $U=R\Gamma(C,\OO)$, now of ranks $0,-b$, the answer is
\begin{equation}\label{degreeone}
 \sigma^b\Icur_1=\sigma^b\Ipl_1=(-1)^b q^{-b}(1-q)^b(1-\kappa q)^b\,
            \frac{\lambda_{-\kappa^{-1}t}(A)}{\lambda_{-t}(A)} .
\end{equation}

Write $S_n=C^{(n)}$, $V_n=\pi_*\OO_{\mathcal D_n}$ for its tautological
bundle, $T_n=T_{S_n}$, and $\operatorname{Nm}_n F=\det\pi_*(F|_{\mathcal D_n})/\det V_n$.
Here $\mathcal D_n$ denotes the universal divisor. The line $E=\OO(\mathcal
D_n)$ contributes $T_n$ beyond $R\pi_*\OO$ by the divisor sequence.

\smallskip\noindent\emph{The local curve.} For $m=1$ the polarization is $T_n+tA$ with $j=n-b$.
The fixed obstruction gives $\lambda_{-c}(T_n)$.
The identity
$(-\kappa)^n(\det T_n)^{-1}\lambda_{-c}(T_n)=
\lambda_{-\kappa}(T_n^\vee)$
absorbs the sign of $n$ and the twist. The moving part gives the same
quotient as above. The Hodge generating series of the symmetric
powers is
\[
 \sum_{n\ge0} q^n\chi(S_n,\lambda_{-\kappa}\Omega^1_{S_n})
 =\frac{(1-q)^g(1-\kappa q)^g}{(1-q)(1-\kappa q)} .
\]
Indeed the two even Hodge classes are symmetric generators and the
two $g$-dimensional odd spaces are exterior generators. This gives \eqref{degreeone} by the symmetric power calculation of \cite{macsym}.

\smallskip\noindent\emph{The plane.} The $q$-fixed tangent at $\mathcal D_k$ is $T_k-cV_k$,
and the moving term $qU+(c/q)U$ is independent of $k$. Indeed the divisor sequences for $\OO(\mathcal D_k)$ and $\OO(-\mathcal D_k)$ give $T_k$ and $-V_k$ respectively. Finite duality
identifies $T_k^\vee$ with $\pi_*(K|_{\mathcal D_k})$. After cancelling
$\det U$, the fixed contribution including the sign is
\[
 (-c)^k \det(T_k^\vee)\operatorname{Nm}_k(L/K)\lambda_{-c^{-1}}(V_k^\vee)
       =\operatorname{Nm}_k L\,\lambda_{-c}(V_k).
\]
Pushing the $i$th exterior term gives
$\sym^{k-i}A\otimes\Lambda^i A$ in $K$-theory. For addition $a:S_i\times S_{k-i}\to S_k$, evaluation gives
$\Lambda^i V_k\to a_*\det V_i$, with $V_i$ pulled from the first factor.
The target consists locally of polynomials alternating in $i$ roots and
symmetric in the rest. Eliminate the complementary elementary functions
by dividing the total generating polynomial by that of the chosen roots.
Reduce each remaining alternating determinant by the common monic
degree-$k$ equation. The determinants with powers between $0$ and
$k-1$ are images of the wedge basis. Thus evaluation is onto through
collisions. It is generically an isomorphism with locally free source,
so injective. Norm multiplicativity and derived K\"unneth give the push.
Summing with $(-c)^i t^k$ recovers $\lambda_{-ct}(A)/\lambda_{-t}(A)$.
The moving term gives $(-q)^{-b}(1-q)^b(1-\kappa q)^b$ since $[U]=-b$.
This proves the whole formula again.

For $g=1$ the prefactor in \eqref{degreeone} is one. The two
descriptions already agree on an elliptic curve, where the cotangent
line of the curve will give us no information about a collision.
For larger curve degree there are several lines over $C$ and a
section relates their divisors. We next describe those relations.

%% file: boxes.tex
\section{Divisors on a thickened curve}\label{sec:boxes}

\subsection{One divisor for each box}
For a pair fixed by the full fiber torus, at the generic point the section generates a finite monomial quotient
in the two transverse coordinates. Its standard monomials make the
diagram $\lambda$. At a closed point allow the line for box $(i,\nu)$ to
grow by an effective divisor $D_{i\nu}$. On $X$ its underlying line is
$L^{-i}M^{-\nu}\OO(D_{i\nu})$. Multiplication to a neighbor, after
cancelling the coordinate line, is an inclusion. For example
\[
 \begin{matrix}
 \OO(D_{00})&\hookrightarrow&\OO(D_{10})\\
 \big\downarrow &&\big\downarrow\\
 \OO(D_{01})&\hookrightarrow&\OO(D_{11}).
 \end{matrix}
 \qquad
 \begin{matrix}0&1\\1&2\end{matrix}
\]
The array gives possible local lengths. The sum of the divisors is the
first recorded divisor on $X$. Expanding the moving Euler factors supplies
a second. On $X'$ interchange their roles.

Here and below $D_{i\nu}$ records the vanishing of the monomial
applied to the section in the corresponding weight line. Arrows
to the right and down impose $D_{i\nu}\le D_{i+1,\nu},D_{i,\nu+1}$ whenever
the indicated boxes exist. At a fixed point of the curve the
multiplicities $d_{i\nu}$ form a weakly increasing filling $d$ of
$\lambda$. We write $|d|=\sum d_{i\nu}$. Only finitely many points
have a nonzero filling.

Write $h,l$ for the hook and leg lengths of a box, counting the
box in its hook and excluding it from its leg. Put
$H_\lambda=\sum_{\square\in\lambda}h$.
On $X$ the contribution of a box to $\chi(E)$ is
$-b(1+i+\nu)+\deg D_{i\nu}$. Summing arms along rows and legs along
columns gives $H_\lambda=\sum(1+i+\nu)$. On $X'$ the box line is
$\OO(D_{i\nu})$ with its character. Thus the total lengths of the
box divisors at $q^jt^k$ are, respectively,
\[
                   n=j+bH_\lambda,\qquad k .
\]
In particular the shift in the first length depends on the shape.
By \cite[Prop.~7.1]{w1}, to compare the two contributions it suffices
to compare on a disk the coefficients of lengths $(a,e)$ for
$0\le a\le n$, $0\le e\le k$. We prove this implication in
\S\ref{sec:family}. The remaining length on each side comes from
expanding the Euler factors, as in the symmetric powers in
\S\ref{sec:degreeone}.

\subsection{Weights on a disk}
Let $p$ be the cotangent character of the disk, $z$ the frame character
of $L$, $s=p/c$. The weights on the two lines of $X$ are $tz,s/(tz)$.
The box functions have weights $y^{\nu-i}s^{-\nu}$ with $y=tz$.
On the plane these are $q^{\nu-i}c^{-\nu}$. A pole of order $d$ costs
$p^{-d}$. This explains both the fixed $p$ and the exchange $s\leftrightarrow c$.

For the calculation on $X$ put $x=q$. We first remove the leading
monomial of the unmodified diagram, computed in \eqref{empty}.
Take $s,c$ algebraically independent and put $p=sc$. An alphabet is a finite virtual sum of monomials. We write $U^*$ for inversion of its monomials and $p_r[U]$ for the operation raising them to the $r$th power with their multiplicities unchanged. We use plethystic notation for symmetric functions. In particular $f[Z+U]$ replaces the power sum $p_r[Z]$ by $p_r[Z]+p_r[U]$.

Give a box coordinates $(i,\nu)$ starting at zero, with $i$ increasing to the right and $\nu$ downwards. Let $h$ and $l$ denote its hook and leg lengths. For a filling $d$ put
\[
 E_d=\sum_{(i,\nu)\in\lambda} y^{\nu-i}s^{-\nu}p^{-d_{i\nu}},
 \qquad H_y(E)=\frac{E-(1-y)EE^*}{1-p},\qquad U_d=H_y(E_d)-H_y(E_0).
\]
Write $R_a(\sum n_w w)=\prod((1-aw)/(1-w))^{n_w}$ and
$F_a(z)=\sum_{j\ge0}(a;p)_j z^j/(p;p)_j$, where
$(a;p)_j=\prod_{i=0}^{j-1}(1-ap^i)$. The normalized stable-pair vertex of the disk is \cite[\S2]{w2}
\begin{equation}\label{disk}
 A_{\lambda;c,s}(x,y)=
    \prod_{\square\in\lambda} F_c(y^{h}s^{-l})
    \sum_d (x/c)^{|d|} R_c(U_d).
\end{equation}
Here the sum runs over the weakly increasing fillings. The
denominator $1-p$ in $H_y$ counts functions on the line. Its numerator
is the polarization in \eqref{pol}. Relative to the empty filling the change $U_d$ has rank $|d|$. The virtual canonical root contributes $(\det U_d)^{-1}c^{-|d|/2}$, the reflected dual Euler contributes $(-1)^{|d|}\det U_d$ times $R_c(U_d)$, and the ordered external lines with the counting sign give $(-x)^{|d|}c^{-|d|/2}$. The empty Euler is the displayed hook product from the positive Hilbert tangent. Indeed a hook gives the positive weight $v=y^hs^{-l}$
in the tangent space of the Hilbert scheme of the plane, paired with $s/v$ \cite[(2.10), Prop.~3.19]{nak}.
In our diagram the horizontal point weight is $t_2=y$ and the
vertical one $t_1=s/y$, so that $t_2^{h-l}t_1^{-l}=v$. Expanding the corresponding ratio on the line gives
$\prod_{a\ge0}(1-cvp^a)/(1-vp^a)=F_c(v)$ by the $p$-binomial
identity. Equivalently the quotient of this series by its value
at $pv$ is $(1-cv)/(1-v)$, which gives the coefficients recursively.

On the plane work on the disk, so dualizing a character
with denominator $1-p$ uses $(1-p^{-1})^{-1}=-p/(1-p)$. Put
$U'=R\pi_*(\Delta E-(1-q)\Delta\End E)$ for the change from empty, with $\Delta$ denoting this difference.
For $G=R\pi_*\Delta\End E$ the rank is zero, so
$\det((1-q)G)=q^{-\rk G}=1$. Thus
$\det U'=\det R\pi_*\Delta E$. At length $k$ the norm $(z/p)^k$
turns the signed factor into $(-tz/s)^k/\det U'$. The tangent change
$U'-s^{-1}(U')^\vee$ gives $(-1)^k\det U' R_s(U')$ after reflection.
This recovers the exchanged factor, including $z^k$, as in \cite[\S5]{w1}.

\subsection{Reflection at zero}
The differences $(p^e-1)/(1-p)$ are finite Laurent polynomials.
In $U_d$ a
$y$-degree-zero term could cause trouble only at $1$ or $c^{-1}=s/p$.
Let $(i,\nu)$ be a box in $E$, $(i',\nu')$ one in $E^*$, and $r=\nu'-\nu$.
Only $r=0,1$ need checking. A monomial from the endomorphism
difference includes
\[
    s^r\frac{p^{d_{i'\nu'}-d_{i\nu}}-1}{1-p}.
\]
For equal contents and $r=0$ the difference vanishes. At $r=1$ the
second box is one step southeast, so the powers of $p$ are nonnegative.
For the term $yEE^*$ one needs $i-\nu=i'-\nu'+1$. If $r=0$, the first
box is immediately right of the second and all surviving exponents are
strictly negative. If $r=1$, then $i=i'$ and exponents are nonnegative.
The linear part at zero content has terms $s^{-\nu}p^{-h}$ with $h>0$.
This excludes both singularities.
Negative powers of $y$ cause no pole at $y=0$, since
\begin{equation}\label{reflect}
              R_c(w)R_c(1/(cw))=c .
\end{equation}
For one box $U_d=p^{-1}+\cdots+p^{-d}$. Reflection gives $c^{-d}R_c(U_d)=(s;p)_d/(p;p)_d$, so \eqref{disk} becomes $F_s(x)F_c(y)$.

\subsection{Two boxes in a row}\label{sec:rowexample}
Now try to match the contributions for the row $(2)$ at $[xy^2]$. List the fillings before computing
their weights. The length is one on the first side and two on the
exchanged side. We get $(0,1)$ against $(0,2)$ and $(1,1)$.
Counting alone rules out a bijection of these summands.

The two hooks have lengths one and two. Write $a=(1-s)/(1-p)$, $b_1=(1-c)/(1-p)$,
$b_2=b_1(1-cp)/(1-p^2)$. Call the weight variable $v$ on either
side. The two box lines give $E=p^{-u}+v^{-1}p^{-w}$ for $(u,w)$.
The diagonal endomorphisms cancel in the difference, leaving
\[
 (1-p)U=(p^{-u}-1)+v^{-1}(p^{-w}-1)
 -(1-v)\{v(p^{w-u}-1)+v^{-1}(p^{u-w}-1)\}.
\]
Thus
\[
 \begin{array}{c|l}
 (0,1)&p^{-1}+v-v^2\\
 (0,2)&p^{-1}+p^{-2}+(1+p)(v-v^2)\\
 (1,1)&p^{-1}+v^{-1}p^{-1}
 \end{array}
\]
For $(0,1)$ the hooks are $F_c(v)F_c(v^2)$ with coefficients
$1,b_1,b_2+b_1$ through degree two. Multiply by
$a R_c(v)/R_c(v^2)$. The Euler ratio has linear coefficient $1-c$
and quadratic coefficient zero. For $(0,2)$ interchange $s,c$ and take
the linear term of the two positive factors, giving $(1-s)(1+p)$.
For $(1,1)$ first reflect the negative power,
\[
 s^{-2}R_s(p^{-1})R_s(v^{-1}p^{-1})
       =b_1/R_s(cv).
\]
Expanding at zero now gives the negative correction in the last row.
\[
\begin{array}{llr}
\toprule
\text{filling}&[xy^2]\text{ contribution}&s=3/4,\ c=2\\\midrule
 (0,1)&a\{b_2+(2-c)b_1\}&-8/5\\
 (0,2)&b_2\{a+(1-s)(1+p)\}&2/5\\
 (1,1)&b_1\{a-c(1-s)\}&-2\\\bottomrule
\end{array}
\]
Subtracting the two exchanged rows from the first gives
$(1-s)\{b_1(1-cp)/(1-p)-b_2(1+p)\}=0$.
At the displayed specialization one filling on the left accounts for two contributions of opposite signs on the right. What is left of this cancellation for
an arbitrary shape?

%% file: boundary.tex
\section{Reading the boundary}\label{sec:boundary}

The fillings on the two sides of the disk identity need not agree.
What they have in common is the boundary of $\lambda$. We shall
read this boundary once, recording at each cut a partition for the
filling and another for its interactions across the cut.

\subsection{The diagonal slices}
Let $l_0$ be the number of rows. Trace the boundary in lattice coordinates from $(0,l_0)$ to $(\lambda_1,0)$, increasing $i$ or decreasing $j$ at each step. Call $(1,0)$ a horizontal step ($e=0$) and $(0,-1)$ a downward step ($e=1$). The name refers to the
decrease of the cut height $j$. Since rows are numbered from the
top, this step goes up on the page. Each cut between steps meets a diagonal of fixed content. Read the entries of $d$ on it from southeast to northwest to obtain a partition $\mu$. At a horizontal step $\mu$ grows by a horizontal strip, and at a downward step it loses a horizontal strip, where a strip can be empty. Conversely two interlacing successive partitions impose exactly the inequalities between neighbors on the two diagonals. The number of nonzero parts at any cut is bounded both by the number of preceding horizontal steps and by the number of following downward steps. With empty end partitions these are exactly the possible fillings, and $|d|$ is the sum of the sizes of their slices.

For example, the filling of shape $(3,2)$ and its successive slices are
\begin{center}
\begin{tikzpicture}[x=.64cm,y=.64cm,>=Stealth]
\foreach \i/\j/\val/\shade in {0/0/1/12,1/0/2/24,2/0/4/37,0/1/2/4,1/1/3/12}{
\filldraw[fill=blue!\shade,draw=black!70] (\i,-\j) rectangle ++(1,-1);
\node at (\i+.5,-\j-.5) {$\val$};}
\draw[very thick,blue!65!black,->] (0,-2)--(2,-2)--(2,-1)--(3,-1)--(3,.1);
\foreach \x/\lab/\ii in {4/\emptyset/0,6/(2)/1,8.15/{(3,1)}/2,10.4/(2)/3,12.4/(4)/4,14.4/\emptyset/5}{
\node (n\ii) at (\x,-1) {$\lab$};}
\foreach \i/\j/\lab in {0/1/H,1/2/H,2/3/D,3/4/H,4/5/D}
\draw[->] (n\i) -- node[above] {$\lab$} (n\j);
\foreach \i in {1,2,3,4}\node[below=2pt of n\i,font=\small] {$\alpha_{\i}$};
\node at (9.2,-2.9) {\small $2+4+2+4=12$};
\end{tikzpicture}
\end{center}
The five entries of the filling have sum $12$, also the total size of the four interior slices. A single horizontal step can thus carry more than one unit of Euler degree. The last downward step removes four boxes. We shall now explain the lower labels $\alpha_i$.

\subsection{Two spaces of symmetric functions}
Let $V$ and $W$ be copies of the symmetric functions with monic Macdonald bases at $(p,s)$ and $(p,c)$ respectively. The slices $\mu$ index the basis of $V$ and the lower labels $\alpha_i$ in the figure index that of $W$. We write $P,Q$ for mutually dual Macdonald functions, using the parameters of the indicated space. If $\alpha$ is a partition, write $|\alpha|$ for its size. In $V\otimes W$ denote the two degrees by $N_1,N_2$ and the tensor of the two constants by $e_0$. In either factor the vacuum vector is the degree-zero symmetric function $P_{\varnothing}=1$. The vacuum projection sends a symmetric function to its constant term times $1$. Applying this projection on both sides of an operator in one factor selects the matrix block indexed by the empty partition in both row and column of that factor. The Cauchy kernel in $W$ is
\[
 \Pi_c[ZU]=\exp\sum_{r\ge1}\frac{1-c^r}{r(1-p^r)}p_r[Z]p_r[U].
\]
Set $K(v,u)f[Z]=\Pi_c[Zv]f[Z+u]$. Its coefficient from $P_\beta$ to $P_\alpha$ is $\sum_\gamma Q_{\alpha/\gamma}[v]P_{\beta/\gamma}[u]$ by the skew Cauchy formula \cite[Ch.~VI, \S7]{mac}.

For a step from $\mu$ to $\nu$ form the alphabets
\begin{equation}\label{alph}
 \begin{split}
 \chi_\mu&=1+(s-1)\sum_{j\ge1}s^{-j}(p^{\mu_j}-1),\\
 v_e&=(\chi_\mu-s^{-e}\chi_\nu)/(s-1),\qquad
 u_e=(s^e\chi_\nu^*-s\chi_\mu^*)/(s^{-1}-1).
 \end{split}
\end{equation}
We shall obtain $v_e,u_e$ as first differences of sums along the
two adjacent diagonals in the proof of Proposition~\ref{transfer}.
As a matrix on $V$ with entries acting on $W$, the two unweighted steps are
\begin{equation}\label{T}
 T_{\mu\nu}=P_{\nu/\mu}[1] K(v_0,u_0),\qquad
 (T_D)_{\mu\nu}=Q_{\mu/\nu}[1] K(v_1,u_1).
\end{equation}
The strip coefficients here have parameters $(p,s)$. The row index is the earlier cut. Introduce a formal variable $\eps$ to record total degree. In the operator calculations $\mathsf{X},\mathsf{Y}$ will denote the scaled variables $\mathsf{X}=\eps x$, $\mathsf{Y}=\eps y$. Put
\[
 L_0=\mathsf{X}^{N_1}\mathsf{Y}^{N_2},\qquad k_0=c^{-N_1}s^{-N_2},\qquad
 H=T L_0,\qquad D=T_D k_0 L_0 .
\]
The letter $L_0$ denotes a degree operator, distinct from the Poincar\'e bundle. Multiplication on the right assigns the counting monomial to the later cut.

\subsection{An interaction across two cuts}
Take the row $(u,w)$ of \S\ref{sec:boxes}. Its three steps are
$H,H,D$, with first labels $\varnothing,(u),(w),\varnothing$.
In what follows use parentheses for position in the word.
For example $u_{(1)}$ is $u_0$ for its first horizontal step,
whereas $u_{(3)}$ is $u_1$ for its downward step.
For these labels the successive $(v_{(i)},u_{(i)})$ in \eqref{alph}
give
\[
 u_{(1)} v_{(2)}=1-p^{w-u},\qquad
 u_{(2)} v_{(3)}=1+s p^w-s p^{w-u},\qquad u_{(1)} v_{(3)}=p^{w-u}.
\]
When $(u,w)=(0,1)$ the three interactions therefore give
\[
     \Pi_c[\mathsf{Y}(1-p)]\,\Pi_c[\mathsf{Y}]\,\Pi_c[p\mathsf{Y}^2].
\]
The third factor joins the first step to the last. To see where it
comes from, apply the operators in \eqref{T} to the constant $1$
from the right. The translation by $u_{(1)}$ from the first step
reaches the multiplication at the third after two scalings by $\mathsf{Y}$.
The intermediate Macdonald label records precisely what has to be
carried through the intervening step. In fact the last factor is
$F_c(p\mathsf{Y}^2)=F_c(\mathsf{Y}^2)/R_c(\mathsf{Y}^2)$, while
the first equals $R_c(\mathsf{Y})$. They recover the two
nonconstant terms of $U_{(0,1)}$ in the row calculation.

For one box the word is $HD$. A first label $(d)$ gives
$u_H=sp^{-d}$ and $v_D=p^d/s$. Their contraction is
$\Pi_c[\mathsf{Y}]=F_c(\mathsf{Y})$ regardless of $d$. The strip and its return give
$\mathsf{X}^d(s;p)_d/(p;p)_d$, recovering $F_s(\mathsf{X})F_c(\mathsf{Y})$.

\begin{proposition}\label{transfer}
Replace the boundary steps of $\lambda$ by $H,D$ in order and denote the resulting word by $W_\lambda(H,D)$. Then
\[
   A_{\lambda;c,s}(\eps x,\eps y)
          =e_0^{\mathsf T}W_\lambda(H,D)e_0 .
\]
\end{proposition}

\begin{proof}
Fix the first partition at each cut. Let $e_i$ be the step type and $r_i$ the number of downward steps remaining after step $i$. The coefficient of the filling at $y=0$, with $x^{|d|}$ removed, is the product of the one-variable strip coefficients in \eqref{T}, with a factor $c^{-|\nu|}$ for each downward step. This is the termwise Macdonald weight of \cite[\S5, Lem.~5.1]{w1}, using the interlacing formula of \cite[(19), Prop.~7 and \S3.7, Lem.~2]{ds}.
Here is the convention needed when a diagonal has zero entries.
Let $m_j$ be the number of boxes of content $j$. Pad the partition
on this diagonal with zeros to $m_j$ parts. In particular the framing
factor of \cite[(19)]{ds} on the central slice $\mu$ is
\[
       \prod_{i=1}^{m_0}
       \frac{(s^{m_0-i+1};p)_{\mu_i}}{(p s^{m_0-i};p)_{\mu_i}} .
\]
Indeed the slice lists the heights in reverse order. Thus the length
in the exponents in \cite[(26)]{ds} is the padded length. For the
square $(2,2)$ with a single unit in the southeast corner the slice is
$(1,0)$ and its framing factor is $f=(1-s^2)/(1-ps)$.
It is instructive to complete this example. Put $a=(1-s)/(1-p)$.
In \cite[(19)]{ds} the arrows into and out of the central diagonal
give $a$ and $ca$ respectively, and the two off-diagonal
endomorphisms give $1/f$ and $1/(ca)$. For the negative length
difference use $(z;p)_{-1}=1/(1-z/p)$. The product including
the framing is therefore $a$. This is exactly the weight of
the one nontrivial removal in the word $HHDD$, after the
counting variable is removed.

For the shift put $L_j=\max(0,-j)+m_j$, the height
of the cut. In their variables take
$(q,\hbar)=(p,s)$ and $z_j=x c^{-\mathbf1_{j<0}}$. The shifted
variable is
\[
 \widehat z_j=(s/p)^{m_{j-1}-m_j+\mathbf1_{j=0}}z_j
              =x c^{L_j-L_{j-1}}.
\]
Thus each later slice $\nu$ receives $x^{|\nu|}$ and precisely the
downward steps give $c^{-|\nu|}$. This uses the value at $y=0$ for each filling, before summing over fillings.

To restore the $y$-dependence write $V_d=E_d^*$ and
\[
   C_h(d)=[y^h]\{sV_d+V_d^*-(1-y)(1-s/y)V_dV_d^*\}.
\]
For the filling $(0,1)$ of the two-box row, $V_d=1+py$.
Only $yV_dV_d^*$ contributes to $C_2(d)$, giving the $p$ in
$\Pi_c[p\mathsf{Y}^2]$ above.

By the definition of $H_y$, $(1-p)(U_d-c^{-1}U_d^*)$ is the difference of this character at $d$ and at $0$. Reflect the negative powers by \eqref{reflect}. For a positive
monomial $w$, $\log R_c(w)=\sum_{r>0}(1-c^r)w^r/r$.
The factor multiplying the value at $y=0$ in \eqref{disk} is consequently
\[
 \exp\sum_{h,r>0}\frac{1-c^r}{r(1-p^r)}y^{hr}p_r[C_h(d)] .
\]
Indeed the $d=0$ terms removed in the difference are restored by the hook product. To see this and to compute $C_h(d)$, put $v_{(i)}=v_{e_i},u_{(i)}=u_{e_i}$ at successive steps. One has
\begin{equation}\label{diagfact}
 C_h(d)=\sum_{j-i=h}s^{r_{j-1}-r_{i-1}}u_{(i)} v_{(j)}\qquad (h>0).
\end{equation}
Let $l_0$ be the number of rows. On the diagonal $a-j=i-l_0$
put $Z_i=\sum_{a-j=i-l_0}s^jp^{d_{aj}}$, with $Z_i=0$ outside
the path. Summing along this diagonal gives
\[
 B_i=(s-1)Z_i+s^{\max(0,l_0-i)}=s^{r_i}\chi_{\mu^{(i)}} .
\]
The two alphabets in \eqref{diagfact} are first differences.
\[
\begin{aligned}
 s^{r_{i-1}}v_{(i)}
 &=\frac{B_{i-1}-B_i}{s-1}
   =Z_{i-1}-Z_i+s^{l_0-i}\mathbf 1_{i\le l_0},\\
 s^{-r_{i-1}}u_{(i)}
 &=\frac{B_i^*-sB_{i-1}^*}{s^{-1}-1}
   =Z_i^*-sZ_{i-1}^*+s\mathbf 1_{i>l_0}.
\end{aligned}
\]
Multiply the second line at $i$ by the first at $i+h$ and sum.
The two indicator functions have disjoint supports since $h>0$.
The second indicator contributes
$s\sum_{i>l_0}(Z_{i+h-1}-Z_{i+h})=sZ_{l_0+h}$.
The first contributes $Z_{l_0-h}^*$ by the same cancellation
with successive powers of $s$. Writing $J_h=\sum_i Z_{i+h}Z_i^*$,
the quadratic part is $J_{h-1}-(1+s)J_h+sJ_{h+1}$.
Together these are exactly the terms of $C_h(d)$.

At empty heights only a horizontal step followed by a downward step contributes. Such pairs are the boxes of $\lambda$, and their distance and difference in height give $h$ and $-l$.

It remains to contract the second labels in \eqref{T}. For fixed first labels the action of a step on a function of $Z$ is multiplication by $\Pi_c[Zv_{(i)}]$ followed, on its argument, by $Z\mapsto \mathsf{Y} s^{-e_i}(Z+u_{(i)})$. Thus a factor inserted at step $j$ contracts with the translation at $i<j$ with argument
$\mathsf{Y}^{j-i}s^{-\sum_{i\le h<j}e_h}u_{(i)}v_{(j)}$. This is the summand of \eqref{diagfact} with its power of $\mathsf{Y}$. The empty end labels remove all remaining factors involving $Z$. Every coefficient uses finitely many intermediate labels, since their total size is paid for at the corresponding cut. Multiplication by the first-label weights $\mathsf{X}^{|d|}$ finishes the proof.
\end{proof}

\subsection{What must a single change of basis do?}

A prime exchanges $(\mathsf{X},\mathsf{Y};c,s)$ with $(\mathsf{Y},\mathsf{X};s,c)$, then interchanges
the two tensor factors to write the result in the original order.
In particular the degree operators $L_0,k_0$ are unchanged.
Put $\kk=\QQ(s^{1/2},c^{1/2})$. The following result is proved
in \S\S\ref{sec:torus}--\ref{sec:down}.

\begin{theorem}\label{simultaneous}
There is an invertible matrix $S$ on pairs of partitions, with
entries in $\kk(x,y)[[\eps]]$, such that
\[
 HS=SH',\qquad DS=SD',\qquad
 Se_0=e_0,\qquad e_0^{\mathsf T} S=e_0^{\mathsf T}.
\]
For $S$ and $S^{-1}$ the entry from total degree $j$ to degree $i$
has order at least $\max(0,j-i)$ in $\eps$.
\end{theorem}

\begin{proof}[Proof of Theorem~\ref{local} from Theorem~\ref{simultaneous}]
As in the two-box row of the introduction, insert $S$ on the
right of the word and pass it to the left, one step at a time.
The two identities for $e_0$ and $e_0^{\mathsf T}$ then give the same
matrix entry for the original and exchanged words.
The products are well defined since each letter pays the degree
of its column in powers of $\eps$, and the bound on $S$ pays for
any decrease in degree. Proposition~\ref{transfer} gives the identity
at $(\mathsf{X},\mathsf{Y})$. The substitution $(x,y)\mapsto(\eps x,\eps y)$ is
injective and the disk series have coefficients in $\QQ(s,c)$.
\end{proof}

\subsection{Could one work one degree at a time?}\label{sec:projected}
Let $\Pi_i$ project onto total degree $i$ and write
$B_{ij}=e_0^{\mathsf T} H\Pi_i H\Pi_j D e_0$. A degree-preserving $S$ would
commute with both projections. The same three moves would give
$B_{ij}=B'_{ij}$. Test $[\mathsf{X}\mathsf{Y}^2]B_{21}$.

The first label weakly increases along the two horizontal steps. The two first-label sizes sum to one, so they are
$0,1$. The second sizes must be $2,0$. On the first step, evaluation at
the single letter $s$ kills $(1,1)$, leaving $(2)$. The successive
entries are therefore
\[
     \mathsf{Y}^2 s^2,\qquad \mathsf{X}Q_{(2)}^{(p,c)}[(1-p)/s],\qquad
                 (1-s)/(1-p).
\]
The middle factor follows by expanding
$\Pi_c[z(1-p)/s]=(1-cz/s)/(1-z/s)$. Its $z^2$ coefficient is
$(1-c)/s^2$. On the exchanged side the strip sizes sum to two and
the second cut has degree one. Both strips' intermediate partitions
must be $(1)$. The middle step then has $v_0=0$. Translating the
constant $1$ cannot create the missing degree-one label. Hence
\[
 \boxed{[\mathsf{X}\mathsf{Y}^2]B_{21}=\frac{(1-s)(1-c)}{1-p},
      \qquad [\mathsf{X}\mathsf{Y}^2]B'_{21}=0.}
\]
At $(s,c)=(3/4,2)$ the two entries differ by $1/2$.
Thus even though a fixed boundary suffices, its intermediate degrees
must be allowed to mix.

To follow the construction of $S$ directly, turn to the two
degree-one states in \S\ref{sec:torus}. They already force the
dependence on the ratio $y/x$. Alternatively, take
Theorem~\ref{simultaneous} for the moment and return to the curve.
The fillings at one point have been summed without changing the
diagram. This is precisely what allows the same generic thickening
to be used at every point of $C$.

%% file: family.tex
\section{From the disk to the Picard variety}\label{sec:family}

We give the reduction of \cite[Prop.~7.1]{w1} in the conventions
of Theorem~\ref{family}, including the integral step.
Fix $m$, a diagram $\lambda$ of size $m$ and a coefficient $q^jt^k$.

\smallskip\noindent\emph{Reduction to a finite rectangle.}
Put $n=j+bH_\lambda$. For $n,k\ge0$ equality in
Theorem~\ref{local} for all coefficients $[x^a y^e]$ with $0\le a\le n$, $0\le e\le k$
implies equality of the two contributions of $\lambda$ after
localizing the volume character. If either length is negative the
contributions vanish. The sum over $\lambda$ requires no such
localization.

Our calculation on the disk retained both
fiber characters. It can therefore introduce denominators in the
volume character. To see why these disappear we will first do less
localization. We then return to the full torus to compare the individual
diagrams.

\subsection{The proper pushforward}
Let $\mathcal M$ be either moduli space of pairs, with the Euler
characteristic fixed. Let $T$ be the fiber torus, allowing the double
cover for $\sigma$, and $A$ the circle acting on the two coordinates
of the threefold with weights $1,-1$. Thus the expansion variable for
$A$ is $t$ on $X$ and $q$ on $X'$. The projection of the support to
$C$ is finite. A connected circle acts trivially on the set of points
in any invariant finite fiber. Its only fixed point in the plane is
the origin.

Consequently $\mathcal M^A$ is proper over $B$. Indeed compactify
each plane bundle to a projective bundle $Y$. Stable pairs with
the given numerical data and support disjoint from infinity form
an open of the projective relative moduli space
\cite[Thm.~1.1, Lemmas~2.8, 2.10 and Rem.~4.6]{lin}. Here we use
a linearized relatively ample line, source $\OO_Y$, a linear
Hilbert polynomial and a stability parameter of degree at least one.
The conditions on pairs are then exactly purity and finite cokernel.
The section and Quot constructions carry the induced torus action,
so the projective embedding may be taken equivariant. Over a
discrete valuation ring a fixed pair on the generic fiber extends in
this projective space. The sheaf is flat, so its support lies in the
closure of the generic support, hence on the zero section set-theoretically.
The extension stays in the open, and is fixed by separatedness.

We use the stable-pair obstruction theory relative to $B$. For
clarity, with $\mathcal I$ the universal pair complex and $f$ the
projection from $Y\times_B\mathcal M$ to $\mathcal M$, its cotangent
form is
\[
 (Rf_*R\mathcal Hom(\mathcal I,\mathcal I)_0)^\vee[-1]
                 \longrightarrow L_{\mathcal M/B}.
\]
The subscript means trace-free. The determinant of the pair complex
is fixed and the trace-free summand is supported away from infinity.
The map is adjoint to the relative Atiyah class in the moduli
direction. It can be formed on the torus quotients by taking the
Atiyah class over $[Y/T]$ \cite[\S\S4--5]{kuhn}. On pulling back
to the smooth atlas this gives the ordinary map. Its truncation is
the obstruction theory for simple perfect complexes of fixed determinant
\cite[Thm.~4.1, Cor.~4.3 and \S4.5]{ht}, with the stable-pair hypotheses and two-term amplitude
of \cite[Thm.~2.7, Lem.~2.10 and (2.13)]{pt}. The complex on the left commutes with
base change by perfection and flatness of $f$. In particular we have kept the deformations
of $L$ in the base.

Here is why the fixed-determinant deformation test applies when
the threefold varies. For a family $I$ of the complexes over a test
scheme, identify its determinant with $\OO$ (twist off a base line
if necessary, since the rank is one). Off the support of $h^1(I)$
the perfect amplitude is $[-1,0]$. In a local presentation
$[U\to V]$ the ranks differ by one. The maximal minors give a
map $I\to\det I$ equal to the determinant identification on the
line-bundle locus. It extends uniquely from that locus on this open.
Indeed its complement has fiber codimension at least two and the
dual complex has amplitude $[0,1]$ there. Across the remaining finite
support the fiber codimension is three and the dual has amplitude
$[-1,1]$. In both cases local cohomology of the dual with that
support vanishes below degree two, by relative depth for a smooth
family. The resulting map commutes with base change by uniqueness.
On fibers it is the pair projection up to a unit
\cite[Lem.~1.20]{pt}. Its cone has fibers concentrated in degree
zero and hence is a flat family of sheaves. This recovers the pair
and its section also over square-zero extensions.
\subsection{Integral pullback before expansion}

For the fixed inclusion $i$, resolve
the moving part of the restricted obstruction theory in cotangent
degrees by $N^\bullet=[N^{-1}\to N^0]$. Work relative to $B$ throughout. Equivariant
quasi-projectivity and amplitude $[-1,0]$ give the two-term resolution
by truncating a locally free resolution. For full torus $T$, internal
circle $A$ and pair space $\mathcal M$, work on representable maps
\[
 [\mathcal M^A/T]\longrightarrow [\mathcal M/T]\longrightarrow [B/T].
\]
These maps are of Deligne--Mumford type. The conormal $I/I^2$ is generated
by functions of nonzero $A$-weight and is moving. By transitivity the
moving cotangent of the inclusion is the moving restriction of
$L_{\mathcal M/B}$ shifted by one.
The map $N^0[1]\to L_i$ is induced by the inclusion
$N^0\to N^\bullet$ followed by the moving obstruction morphism,
shifted via this identification. It surjects on
$h^{-1}$ and both $h^0$ vanish.
Since the fixed part of $L_i$ vanishes in degrees $-1,0$,
transitivity also identifies the fixed restriction of the
obstruction theory as an obstruction theory for $\mathcal M^A/B$. The two identities needed are
\[
 i^!i_*\alpha=\lambda_{-1}(N^0)\alpha,\qquad
 i^!\OO^{\rm vir}=\lambda_{-1}(N^{-1})\OO^{\rm vir}_{\rm fix}.
\]
The first is the zero-section Koszul calculation for a closed embedding
with this obstruction theory. For the second the compatible triangle
splits into the fixed identity and
the rotation of the triangle for $N^0\to N^\bullet$ on moving parts.
Explicitly, denoting the fixed theory by $E_f$, this gives
\[
\begin{array}{ccccc}
 E_f\oplus N^\bullet &\longrightarrow& E_f\oplus N^{-1}[1]
                        &\longrightarrow& N^0[1]\\
 \downarrow &&\downarrow&&\downarrow\\
 Li^* L_{\mathcal M/B}&\longrightarrow& L_{\mathcal M^A/B}
                        &\longrightarrow& L_i .
\end{array}
\]
On $E_f$ the first horizontal map is the identity. The extra summand
$N^{-1}[1]$ maps to zero in the bottom row. The last vertical map
uses the connecting sign of the rotation. This is a morphism of
triangles because the middle cotangent complex is fixed.
Composition of pullbacks leaves the fixed theory with the extra
obstruction $N^{-1}[1]$. Its zero section gives the second exterior
factor. Apply \cite[\S1.3.2, Props.~2.11 and 2.14]{qu} in integral coherent $K_0$ on the
quotient stacks and the zero-section proof of \cite[Lem.~3.6]{qu}. The equivariant
notation of \cite[\S3.1.2]{qu} already uses rational coefficients. Its localization
theorem alone cannot give the integral conclusion.

Invert $1-\chi$ for characters nontrivial on this circle, using
concentration \cite{thom} with the full torus retained. For surjectivity
alone, take an equivariant projective embedding as a locally closed
subscheme. Outside the fixed locus two eigen-coordinates of distinct
$A$-weights are nonzero. Their ratio trivializes such a character on
that open. A finite cover and coherent localization on successive closed
complements kill the complementary group after inversion. Choose a preimage of $\OO^{\rm vir}$ and apply $i^!$.
The pullback is linear over the representation ring. Split off the circle
and expand in its character. Every moving Euler has leading coefficient
$1$ or a signed determinant line. Its inverse has integral Laurent
coefficients. Dividing the two identities gives the fixed virtual class
times $\lambda_{-1}(N^{-1})/\lambda_{-1}(N^0)$. Proper pushforward
leaves a Laurent polynomial in the residual character at each order.
Localize once more for the residual torus on the proper fixed
scheme. By the projection formula, the restriction of the first moving
Euler then multiplies the second one. The two weight decompositions
commute, so the product is exactly the full moving Euler. Denominators introduced at this second step need only cancel
in that sum.

\subsection{The lower bound and the contribution of the empty filling}
As observed in \S\ref{sec:boxes}, on $X$ the line of a box $(i,\nu)$ has Euler characteristic
$-b(1+i+\nu)+|D_{i\nu}|$. Summing the arms and legs in the diagram
gives $\sum(1+i+\nu)=\sum h=H_\lambda$. In a linear extension the
position of this box is at least $1+i+\nu$, so $H_\lambda\le m(m+1)/2$.
On $X$ the paired Euler ratio reflects a negative power of $t$ by
$R_c(w)=c/R_c(1/(cw))$, leaving only a volume scalar out front.

On $X'$ the counting degree $k$ is the sum of the box lengths. The
danger is an additional power of $q$ from a modification. Suppress
the volume character only when taking ranks. Put
$V=\sum q^{\nu-i}$ and $P_1=\sum |D_{i\nu}|q^{\nu-i}$. The change in
the tangent character is
\[
 F=P_1-P_1^*-(1-q)(1-q^{-1})(P_1 V^*-VP_1^*),
\]
where star now inverts $q$. The two parts of each endomorphism
difference have the lengths of the two box divisors with opposite signs.
Hence $F^*=-F$. Reflection shifts the initial exponent by
$\sum_{h>0}h[q^h]F=F'(1)/2=P_1'(1)$ since the quadratic term has a
double zero at $1$. The inverse determinant contributes $-P_1'(1)$.
For a single extra unit in box $(1,0)$, for example, $P_1=q^{-1}$.
The rank difference shifts by $-1$ and the determinant shifts by $+1$.

The empty plane character in ranks is $-b$ times the Hilbert tangent.
The positive $q$ weights have exponents $h$, giving $-bH_\lambda$.
We can now compute the common scalar, before multiplying by $\sigma^{mb}$.
On the local curve let
$V_+=\sum R\pi_*((tL)^h(\kappa K)^{-l})$. The empty Hilbert tangent after
push is $V_+-\kappa V_+^\vee$, so $Q=P-V_+=\kappa Q^\vee$.
Integral volume exponents pair as $w,\kappa/w$ with no fixed weight.
For each pair its two bundle determinants cancel and the character is
$\kappa$ to the rank of one member, giving $\det Q=\sigma^{\rk Q}$.
Thus replacing $P$ by $V_+$ preserves the root. Now
$j+\rk V_+=-bH_\lambda+b\sum(h-2l-1)=-b\sum(2l+1)$.
On the plane $\deg(L/K)=\chi(\OO)=-b$ cancels the empty box
characters of the determinant against the pairing. The positive
$q^hc^{-l}$ gives $(-1)^bq^{-bh}c^{bl}$, with $c^{mb/2}$ from the
twist. Thus both give \cite[\S7.1]{w1}
\begin{equation}\label{empty}
 (-1)^{mb} q^{-bH_\lambda}
          c^{\,b\sum_{\square}(l+1/2)} .
\end{equation} For a row of two boxes
it is $q^{-3b}c^b$ and for a column it is $q^{-3b}c^{2b}$.
The agreement of the lower exponent does not make the scalar
shape-independent.

The half-weights disappear since $mb+j+\rk P=2(j+D_m)$ and
$\sigma^{mb}c^{k+mb/2}=c^k$. At $q^jt^k$ only diagrams with
$n=j+bH_\lambda\ge0$ occur. Their required local rectangles are
finite. For $g=1$, $b=0$, there are no negative powers of $q$.

This proves membership of the normalized degree sums in the ring
of Theorem~\ref{family}. It remains to prove equality.

\subsection{The virtual sheaf at a collision}
A smooth example will not test the use of a virtual structure sheaf.
Use a square of box lengths
$\left(\begin{smallmatrix}0&1\\1&2\end{smallmatrix}\right)$.
On a coordinate line the two length-one divisors have roots $u,v$.
Let $r,s_0$ be the remaining roots of the last divisor along the two
routes. The conditions are equality of the two monic quadratics,
\[
           u+r=v+s_0,\qquad ur=vs_0 .
\]
Eliminate $s_0$ to get $(u-v)(r-v)=0$. The two planes meet along
a line. There are two independent equations in the sense of a regular
sequence, although the tangent dimension jumps on their intersection.
At the origin the four variables have point weight $p^{-1}$, the two
equations have target weights $p^{-1},p^{-2}$. Thus the virtual tangent
is $3p^{-1}-p^{-2}$, of rank two.

\begin{lemma}\label{nested}
For fixed box lengths the fully fixed space is the incidence scheme of
the box divisors, relatively a complete intersection over $B$.
Its fixed virtual structure sheaf is its ordinary structure sheaf.
\end{lemma}

\begin{proof}
 For fixed lines this description agrees with
\cite[Thm.~6.1]{mon}. We give the verification in families,
retaining the action of a change of coordinate. For the structure
of the incidence scheme compare \cite[Thms.~4.1--4.2]{glmrs}.

A monic polynomial specifies each effective
divisor on a line. Choose the initial one of degree $d_{00}$ and a
monic quotient of degree $\Delta_e$ on each right or down edge,
where $\Delta_e$ is the later length minus the earlier length.
For each square equate the products of the two edge polynomials
between its northwest and southeast corners. Both products have
degree $\Delta_\square$, the difference of those two lengths.
Equality is $\Delta_\square$ coefficient equations. Monic division
is unique over any ring and paths to a box differ by elementary
square moves. This presents the incidence scheme in families.

Write
\[
     \omega=d_{00}+\sum_e\Delta_e-\sum_\square\Delta_\square.
\]
Collecting the coefficient of each box gives the sum over southeast
outer corners minus the sum over the intervening inner corners
(northwest meets of consecutive outer corners). For one nonempty
upper set the selected inner corners require both adjacent outer
corners. A nonempty collection of vertices on a chain contains
strictly fewer edges than vertices. Hence its indicator contributes
at least one. Each local filling is the sum of its positive level-set
indicators. By additivity there are at most $\omega$ support points.
Each allocation has finitely many choices once these points are fixed.
Thus dimension is at most $\omega$. The equation count gives the
opposite bound on every component. In the smooth polynomial space
the equations therefore form a regular sequence locally.

The coordinate calculation is \'etale local on a smooth curve, by
separating the supports. In a family of normal planes the two torus
characters separate the box lines. The monomials applied to the
section give inclusions from the corresponding untwisted box model
into the lines, with finite flat divisor cokernels in the prescribed
length stratum. Cancelling the coordinate line in each arrow recovers
exactly the divisibility relations on these equations. Conversely
those inclusions define all the arrows, and the squares commute by
agreement on the complement of the divisors. Thus the relative fixed
space over $B$ has the same complete-intersection chart.

\smallskip\noindent Take the
weight-zero part for both internal characters in the virtual tangent
on the affine line, retaining the coordinate character $p$. The first
linear term selects the initial box, the dual term none. The four
endomorphism terms select equal boxes, horizontal or vertical
neighbors and opposite corners of a square. With $m$ boxes this gives
\[
 \frac{p^{-d_{00}}-m+\sum_e p^{-\Delta_e}
                   -\sum_\square p^{-\Delta_\square}}{1-p}.
\]
Since $1-m+\#\{e\}-\#\{\square\}=0$, this is the sum of
$p^{-1}+\cdots+p^{-h}$ over polynomial slots of degree $h$, minus
the same sums over equations of degree $h$. It is exactly the chart
tangent minus the equations. For the example this gives
$4p^{-1}-(p^{-1}+p^{-2})$. Globally the divisor sequences give rank
$\omega$, since the empty terms cancel.

Let $E^\bullet_{\rm fix}\to L_{\rm fix/B}$ be the induced perfect
obstruction theory. Both sides have amplitude $[-1,0]$ and the same
rank. The cone has amplitude $[-2,0]$, with $h^0=h^{-1}=0$ by the
obstruction theory axioms. Locally split off the two surjections onto
the rightmost locally free terms successively. What remains is a bundle
in degree $-2$ of rank zero. Thus the map is a quasi-isomorphism and
the virtual structure sheaf is the structure sheaf, including with
the coordinate action. Equal virtual ranks alone would not imply this.

\end{proof}

%% file: descent.tex
\subsection{The first collision}\label{sec:collision}

Suppose a point of the first divisor meets a point of the second.
The ambient surface has two coordinates, one for each point. The
diagonal has a single normal direction. This difference accounts for
two uses of the same character in the proof.

Choose a coordinate on the affine line with cotangent character $p$
and a frame of $L$ of weight $z$. At the origin, pushing on the
product of the two lines divides a derived restriction by $(1-p)^2$.
For one box the coefficient at lengths $(1,1)$ therefore gives the
restriction
\[
 z(1-p)^2[x y]\,F_s(x) F_c(y)=z(1-s)(1-c).
\]
In contrast, for the inclusion $i$ of the diagonal the Koszul
resolution of its one equation, the difference of the two coordinates,
gives $Li^*i_*\gamma=(1-p)\gamma$. Suppose we have proved equality
away from the diagonal. The difference comes from a class $\gamma$
on it. Equality of restrictions then gives $(1-p)\gamma=0$.
We can cancel $1-p$ in the character ring. Had we already replaced
$p$ by the cotangent line on an elliptic curve, this test would
give zero for every $\gamma$.

The row of two boxes gives an actual diagonal term. At lengths
$(1,1)$ on $X$ the only nonempty box divisor is $D_{10}=u$.
Substitute $E=1+(tL)^{-1}\OO(u)$ in \eqref{pol}. The coefficient
of $t$ in $E-(1-tL)\End E$ is $2L-L(-u)$. Keep the variable $v\in C$
before pushing this class along the curve. On the product of curves
we therefore have, with $\Delta$ the diagonal,
\[
             2L_v-L_v(-\Delta)=L_v+i_*L_u .
\]
Restriction at the origin gives $z+z(1-p)$. We can recognize the
two terms in the disk calculation of \S3.4. Indeed
\[
 z(1-p)^2[xy]A_{(2);c,s}
 =z(1-p)^2\frac{1-s}{1-p}
      \left(\frac{1-c}{1-p}+1-c\right)
 =(1-s)(1-c)\bigl(z+z(1-p)\bigr).
\]
Only the second term disappears away from the diagonal.

We carry out the same argument with arbitrary multiplicities.
Remove the scalar \eqref{empty}, fix the coefficient $(n,k)$ and
\emph{then} expand the remaining volume denominators at $\sigma=0$.
We work one Laurent coefficient at a time. The base of the two
divisors is
\[
             C^{(n)}\times C^{(k)}\times B.
\]
Each term in the two calculations is a finite push to this space.
We describe these pushes, compute their restrictions with $p$ still
free, and prove that the restrictions suffice. This is the descent
in \cite[Prop.~7.1]{w1}.

\subsection{The two finite pushes}
On $X$ we add the box divisors to form the first divisor. They
satisfy the inclusions of \S\ref{sec:boxes}. The second divisor has
a different origin. For instance, in degree one the coefficient of
$t$ in a symmetric power series can require an extra point even
when every box divisor is empty.

Separate two operations on the curve. Taking a determinant of a
difference supported on a divisor requires no new point. Taking
a symmetric power of cohomology may introduce one. To see which
occurs, omit the trivial character of the full torus from the
virtual tangent. Lemma~\ref{nested} has accounted for this part.
Write the rest as $\sum u^h A_h$, where $u=t$ on $X$ and $u=q$
on $X'$. For $h>0$ reflection combines weights $h$ and $-h$ in
the inverse Euler to give
\[
 (-u^h)^{\rk A_h}\det A_h\,
          \sym_{u^h}(A_h+A_{-h}^\vee),
 \qquad \sym_z(F)=\sum_{i\ge0}z^i\sym^i F .
\]
Only nontrivial volume weights remain in $A_0$. The unmodified
Hilbert tangent has no such term. To compute $A_0$ or the change
of determinant from the unmodified diagram, use the two divisor
sequences for any line $H$ and box divisors $A,D$,
\[
 R\pi_*(H(A-D)-H)=\pi_*(H(A-D)|_A)-\pi_*(H|_D).
\]
Each term on the right is a vector bundle on the incidence scheme.
We expand the remaining volume denominators as in \S\ref{sec:collision}.

For the symmetric powers keep the entire input, including its
unmodified part. By the formula for the virtual tangent in
\S\ref{sec:lines}, $A_h+A_{-h}^\vee$ is a signed sum of
$R\pi_*J$ for lines $J=H(A-D)$, allowing either divisor to be
zero. A dual summand uses $(R\pi_*J)^\vee=-R\pi_*(K/J)$.
Assign a separate divisor $M_e$ of degree $e$ to each summand
when taking its $e$th power. On $X$ the sum of the $hM_e$
is the second divisor of degree $k$. On $X'$ it is the first
divisor of degree $n$.

For a positive summand take the norm of $J$ along $M_e$.
For a negative one multiply that norm by
$(-1)^e\det\pi_*\OO_{M_e}$. Indeed relative K\"unneth on the ordered
power expresses the symmetric and exterior powers as the invariant
and alternating parts of the push of $J^{\boxtimes e}$. Both
operations are exact in characteristic zero. The symmetric descent
is the norm. For the alternating part
evaluation of $1,u,\dots,u^{e-1}$ at the ordered roots gives the
Vandermonde. Every alternating polynomial is divisible by it with
symmetric quotient, even along the discriminant. This identifies the
additional determinant line there as well. The sign $(-1)^e$ comes
from the exterior power of a negative summand. The roles of the two colors are reversed on the plane side, where the relative determinant includes the norm of $L/K$ on the box divisor. These constructions also describe intersections of the two divisors. Fixed $n,k$ allow only finitely many length allocations, and each Laurent coefficient of the auxiliary expansion is integral.

Addition of divisors is finite, as is clear on ordered roots by
taking quotients by finite permutation groups. Imposing inclusions
and repeated points gives closed subschemes. Hence all the incidence
maps just used are finite. The fixed virtual sheaf on the nested
scheme is its structure sheaf by Lemma~\ref{nested}. All the
tautological factors act on it by perfect classes. The projection
formula and the calculation on the ordered powers show that
integrating the finite push over the two symmetric powers recovers
the original coefficient with \eqref{empty} removed.

\subsection{The local calculation with the coordinate retained}
Write $(p;p)_a=\prod_{i=1}^a(1-p^i)$. Consider a point with local multiplicities $(a,e)$. In a coordinate with cotangent character $p$ and a frame of $L$ with character $z$, the derived restriction of the normalized class at this point is
\begin{equation}\label{punctual}
 z^e(p;p)_a(p;p)_e\,[x^ay^e] A_{\lambda;c,p/c}(x,y)
\end{equation}
in the first theory. For the second replace the series by $A_{\lambda;p/c,c}(y,x)$.

We compute first on the source of the finite map. Return to the
crossing $(u-v)(r-v)=0$. Its ring has character
$(1-p^2)/(1-p)^3$. The numerator is as important as the three
coordinates. In general, by the presentation in Lemma~\ref{nested},
the character for a filling with box lengths $d_{i\nu}$ is
\[
 \frac{\prod_{\square}(p;p)_{\Delta_{\square}}}
 {(p;p)_{d_{00}}\prod_{\text{edges }b}(p;p)_{\Delta_b}} .
\]
Here the numerator runs over elementary squares of adjacent boxes.
The monic coefficients in a slot of degree $d$ have weights
$p,\ldots,p^d$. The equations for the squares form a homogeneous regular
sequence, giving the numerator by the Koszul resolution. Thus the
coordinate ring supplies exactly the inverse cotangent Euler of the
trivial internal character omitted above.

Each additional symmetric power of degree $d$ contributes
$1/(p;p)_d$. To include a bundle on this product of affine schemes
multiply the ring character by its fiber character at the origin.
Indeed lift a homogeneous weight basis of the fiber. The resulting
map from a free module is surjective by graded Nakayama since the
ring is positively graded with degree-zero part $\CC$. Local
freeness gives zero fiber for the kernel, so the same argument
kills the kernel. Apply this coefficientwise to virtual bundles.

If the marked line has weight $v$ at zero, the norm has weight
$v^d$ and $1,u,\ldots,u^{d-1}$ give determinant $p^{\binom d2}$
on the length-$d$ divisor in the coordinate $u$. The two possible
characters are therefore
\[
 \frac{v^d}{(p;p)_d},\qquad
 \frac{(-1)^d p^{\binom d2}v^d}{(p;p)_d}.
\]
They are the symmetric and signed exterior coefficients of
$v/(1-p)$. A divisor twist $A-D$ contributes
$p^{\deg D-\deg A}$ to $v$. Thus summing the allocations gives
the Euler expansion of \S\ref{sec:boxes}, now with the fixed
factor included exactly once. Duality here reads
$(1-p^{-1})^{-1}=-p/(1-p)$. The power $z^e$ comes from $y=tz$
on $X$ and from the norm of $L/K$ on $X'$.

Finite push preserves global sections. On the target the elementary
symmetric coordinates have weights $p,\ldots,p^a$ and $p,\ldots,p^e$.
The Koszul complex of these coordinates computes derived restriction
by multiplying the character just obtained by $(p;p)_a(p;p)_e$.
This proves \eqref{punctual}. We computed characters as rational
functions of the free characters. At each volume coefficient the
derived restriction is an integral torus character, determined by
this calculation. Theorem~\ref{local} identifies the two answers.

\subsection{Changes of coordinate and frame}
We need a space on which the character used in this calculation
has not yet become a line bundle on $C$.
On the polynomial chart let $f,g$ be
monic equations of the divisors of degrees $n,k$ and $T=\operatorname{Spec}\CC[z]/(fg)^2$
over a geometric point. An arrow consists of a coordinate on $T$ with
nonzero derivative separating the support points and a unit changing
the frame. The target polynomials are characteristic polynomials of this
coordinate modulo $f$ and $g$. Over a base ring use the free algebra on a monic quotient. The
characteristic polynomial on a product of monic factors multiplies
along its filtration by the factors, even when they coincide. This
makes substitution well defined on the thickening and its subdivisors.
Explicitly, if $\tilde f,\tilde g$ are the target polynomials and
$\phi$ is the new coordinate, the map of free modules over the base ring $R$
\[
 R[w]/(\tilde f\tilde g)^2\longrightarrow R[u]/(fg)^2,
                 \qquad w\longmapsto\phi(u)
\]
is invertible on each fiber by separation and the nonzero derivative,
hence over $R$. For instance at $f=g=u$ a coordinate fixing zero
is $a u+b u^2+d u^3$ modulo $u^4$, with $a$ invertible.
On $(u)/(u^2)$ it acts by $a$. The same factor occurs on the
cotangent line at zero. If the frame changes by $z$ there,
the induced multiplier on $L/K$ is $z/a$. The conditions are open in
vector bundles, so the source and, by inversion, the target are smooth.
The zero-length pair has no local data.

Take the quotient stack of this smooth groupoid. On the chart the
finite incidence covers are defined by factorizations into monic
polynomials. An allocation of monic factors over a new base is
carried along by the same characteristic-polynomial rule, with inverse
induced by the inverse coordinate. This also treats nonreduced bases.
For subdivisors $A,D$, $\OO(-D)|_A=I_D/I_DI_A$. Invert this line
to get the positive twist. Even when the same support is used twice,
the product ideal contains $(fg)^2$. Derivatives on the first
neighborhood are retained as well. Thus all factors and incidence
maps are natural under the arrows, including the $L/K$ norm. They
define coherent classes on the quotient stack.

An actual divisor pair $(D_1,D_2)$ and $L$ give the same data on $2(D_1+D_2)$.
Choose a \emph{fixed} regular function on a neighborhood of the
support in $C$ with distinct values and nonzero differential there.
Such a function exists by prescribing the first jets on an affine
open. Restrict it to the varying thickening and choose a frame of
$L$ locally along it. This gives a lift to the polynomial chart.
The map in the divisor variables is \'etale, since coprime
decomposition and the chosen coordinates identify the completed
local rings factor by factor. Projection off $B$ is smooth.
As the chart is smooth over the stack, this lift proves flatness
of the map to the stack. We only need one such lift.
Finite pushforward commutes with that pullback on modules. Thus the
class just defined pulls back to the actual family construction.

\subsection{Detection by the strata of the two divisors}

Filter by the number of distinct points of support, beginning with
the open locus of maximal support. At a fixed list of multiplicity
pairs the stratum is a classifying stack. Indeed the distinct factors
can be labeled \'etale locally. The Chinese remainder theorem then
allows a separate change of coordinate and frame at each labeled
point. The stabilizer records the first derivative and frame value
there, and permutations of points of equal type. Higher jets give a
unipotent normal subgroup. Its fixed subspace in any nonzero
representation is nonzero and is stable under the whole group.
Thus every simple representation factors through the indicated
product of tori extended by permutations.

Consider the row $(2)$ on $X$ with divisor degrees $(n,k)=(0,2)$. How can the
second divisor have degree two? We can put two marks on the hook
of length one or one mark on the hook of length two. At a double
point \eqref{punctual} gives
\[
 z^2(1-p)(1-p^2)[y^2]F_c(y)F_c(y^2)
       =z^2(1-c)\big((1-cp)+(1-p^2)\big).
\]
In the first case the tautological bundle on the double divisor has
weights $1,p$. In the second the map $u\mapsto 2u$ has image the
discriminant, with equation of weight $p^2$. This accounts for
the two summands separately.

At two distinct points only the first allocation remains.
Each point supplies an even line of weight $z_i$ and an odd line of
weight $cz_i$ in the exterior algebra. The identity component sees
$z_1z_2(1-c)^2$. A transposition interchanges the mixed terms and
negates the tensor of the two odd lines. Its trace is therefore
$z_1z_2(1-c^2)$. Forgetting permutations would lose this test.

In general, the local polynomials
split into coprime factors. Their divisors, supported bundles and
incidence covers split with them. Symmetric and exterior algebras of
a direct sum become graded tensor products. A determinant of a
relative complex carries its rank parity. Reflection on one line gives
a minus sign with the determinant, and a norm is the quotient of two
determinants of the same rank. On $X$ the difference of polarizations has rank $n$ and its
inverse determinant is accompanied by $(-1)^n$. In the plane modification the sign
$(-1)^k$ accompanies the inverse relative determinant of rank $k$.
These are exactly the signs needed for the graded permutation.

For a homogeneous basis vector of parity $e$, a cycle of length $r$
on its tensor power contributes $(-1)^{(r-1)e}$ from permuting and
$(-1)^{re}$ from supertrace. Their product is $(-1)^e$. Choose weight
bases for the dilation and frame tori. Only words constant around the
cycle contribute to the trace. Thus a cycle sees the original virtual
character at the product of its torus elements. Characters detect classes here, since the group is a finite extension of a torus in characteristic zero. This includes the common
volume variable, which becomes $\sigma^r$ on an $r$-cycle. At fixed total volume degree only finitely
many allocations occur, and only those constant around a cycle survive. This proves equality on
every component of the semidirect product with equal-type permutations,
also for a transposition at two equal types.

In particular \eqref{punctual} proves equality on each stratum,
including its permutation action. To see that this determines the
whole class, center the two monic polynomials at a point of type
$(a,e)$ by their respective means when present. The centered
coefficients of degrees $2,\ldots,a$ and $2,\ldots,e$ vanish on
the stratum. If both colors occur, there is one more equation, the
difference of the means. These are independent coordinates. Thus
the stratum is regularly embedded at this step of the filtration.
Its conormal weights for simultaneous dilation are the listed
degrees, with the extra weight one when both colors occur.

Suppose the difference vanishes on the preceding open. By coherent localization \cite[\S1.3.2]{qu} it is the pushforward of a class on the new stratum.
Derived restriction multiplies that class by the conormal Euler.
Simultaneous dilation commutes with the permutations and grades
the integral representation group. The Euler has constant part one
and all its other terms have strictly positive degree. The least
nonzero degree of the class would survive multiplication. This proves
injectivity and completes the induction.

Pull back to the symmetric powers and push to $B$. Restoring
\eqref{empty} gives equality of the expansions. On the actual
fixed schemes we may recover the localized coefficient before expansion.
Indeed a rank-zero bundle difference lowers the support filtration
on coherent $K_0$, by generic triviality and localization. It acts
nilpotently. A bundle of rank $r$ with nonzero volume weight $h$
therefore has Euler invertible after inverting $1-\sigma^h$, by
comparison with $(1-\sigma^h)^r$. The map
\[
 K^0(B)[\sigma^{\pm1},(1-\sigma^h)^{-1}\ (h>0)]
       \longrightarrow K^0(B)((\sigma))
\]
is injective by clearing denominators. This proves the assertion
for an individual diagram.
\begin{proof}[Proof of Theorem~\ref{family}]
At any $q^jt^k$ there are finitely many diagrams. For each diagram with $n=j+bH_\lambda\ge0$ the comparison uses only local lengths $a\le n$ and $e\le k$, all covered by Theorem~\ref{local}. Sum their equalities. The normalized sums were already shown to belong to the integral Laurent polynomial ring coefficientwise. Each $1-\sigma^h$ with $h>0$ has a unit extremal coefficient and hence is a non-zero-divisor over $K^0(B)$, including in the presence of torsion. The substitution $\kappa=\sigma^2$ is also injective. The equality therefore holds in the ring of the theorem.
\end{proof}

%% file: algebra.tex
\section{Constructing the change of basis}\label{sec:torus}

\subsection{The two labels of size one}
Although $S$ must mix degrees, the equations of Theorem~\ref{simultaneous}
to first order in $\eps$ already determine the constant term of
its degree-one block.
Take the two degree-one labels in the order
$((1),\varnothing),(\varnothing,(1))$. Remove $\eps$ from the corresponding
blocks of the four steps. Put $a_0=(1-c)/s$, $b_0=(1-s)/c$. We get
\[
 H_1=\begin{pmatrix}x&0\\a_0 x&y\end{pmatrix},\quad
 D_1=\begin{pmatrix}x/c&-b_0 y\\0&y/s\end{pmatrix},
\qquad
 H'_1=\begin{pmatrix}x&b_0 y\\0&y\end{pmatrix},\quad
 D'_1=\begin{pmatrix}x/c&0\\-a_0 x&y/s\end{pmatrix}.
\]
For instance $H_{21}$ uses $v_0=(1-p)/s$ and
$Q_{(1)}^{(p,c)}=(1-c)p_1/(1-p)$. For $D_{12}$ multiply the strip
$(1-s)/(1-p)$ by $s^2(1-p^{-1})$ and $y/s$.

Look for a regular $S$ in which a decrease from column degree $j$ to
row degree $i$ costs at least $j-i$ powers of $\eps$. At order one
the vacuum cannot be an intermediate label in these two-by-two
identities because $S$ fixes the vacuum and its dual. A larger label
costs at least two powers on the left of $HS=SH'$ through the column
of $H$, and at least two on the right through $S$ and the degree-one
column of $H'$. The same applies to $D$.

For the constant part $U=\left(\begin{smallmatrix}r&u\\v&w\end{smallmatrix}\right)$
of this block we must have $H_1U=UH'_1$, $D_1U=UD'_1$. Comparing
the off-diagonal entries gives
\[
 u=\frac{b_0yr}{x-y},\qquad v=\frac{a_0xr}{x-y},\qquad
 w=\frac{(x/c-y/s)r}{x-y}.
\]
The row out of the vacuum requires $(x,sy)U=(cx,y)$. Substitution fixes
$r$ and gives
\[
 U=\frac1{x-cy}\begin{pmatrix}c(x-y)&(1-s)y\\ c(1-c)x/s&x-cy/s\end{pmatrix},
 \qquad \det U=\frac{c(x-y/s)}{x-cy}.
\]
The second component and both matrix equations check by multiplication.
Thus a rational dependence on $y/x$ already occurs at order zero.
At $x=cy$ the first component would require $0=c$ for generic
parameters. We must work over a rational function field here even
though the final vacuum coefficients are polynomials in $x,y$.

\subsection{Two triangular matrices}\label{sec:triangles}

What use is the block $U$ if the change of basis cannot preserve
degree? Consider first the horizontal equation. Remove the weights
of the columns and put
\[
 N=c^{N_1}s^{-N_2},\qquad S=PN,\qquad \widehat P=L_0PL_0^{-1}.
\]
The choice of $N$ will be explained by the empty partition at the
end of this section. Since $H=TL_0$ and $H'=T'L_0$, we want
\[
                        T\widehat P=P\,NT'N^{-1}.
\]
Thus a change on the input of $T$ is conjugated by the grading,
whereas the change on the output acts without conjugation.

On the two states above write $N_b=\diag(c,s^{-1})$. Rescale the
second basis vector by $s^{-3/2}$. This gives the two vectors
$P_{(1)}\otimes1$ and $s^{-3/2}1\otimes P_{(1)}$ obtained by
applying the two generators of slope one to the vacuum
(\S\ref{sec:directions}). With
$Z=\diag(1,s^{-3/2})$, the degree-one blocks of $T$ and $NT'N^{-1}$
in this basis are
\[
 M=Z^{-1}\begin{pmatrix}1&0\\a_0&1\end{pmatrix}Z
  =\begin{pmatrix}1&0\\-\gamma&1\end{pmatrix},\qquad
 M^-=Z^{-1}N_b\begin{pmatrix}1&b_0\\0&1\end{pmatrix}N_b^{-1}Z
  =\begin{pmatrix}1&\beta\\0&1\end{pmatrix},
\]
where $\rho=\sqrt{s}$, $\gamma=\rho(c-1)$ and $\beta=(1-s)/\rho$.
Put $u=y/x$. In the same coordinates the answer we found for $U$
gives
\begin{equation}\label{firstsub}
 \begin{split}
 g=Z^{-1}UN_b^{-1}Z
    &=I+\frac{1}{1-cu}\binom{u}{-\rho}(c-1,\beta),\\
 M\widehat g&=gM^-,\qquad
 \widehat g=\diag(1,u)\,g\,\diag(1,u)^{-1}.
 \end{split}
\end{equation}
Passing from $M$ to $M^-$ changes just the two off-diagonal entries.
The correction $g-I$ has rank one.
Consequently, to extend the change of variables to polynomials we
will need to pass just one linear combination of the variables and
one linear combination of their derivatives through a matrix.

\subsection{Ordering the substitutions by slope}\label{sec:requirements}
Recall the two labels at a position in a boundary word. The first
records a diagonal slice of the filling, the second its interactions
across that position. We keep these two spaces $V,W$ throughout.
A generator of degree $d$ on $V$ and one of degree $a$ on $W$ have
relative weight $\mathsf Y^a/\mathsf X^d$. Order these pairs by the
slope $a/d$. Pairs on the same ray have degrees $(dr,ar)$ for a
primitive vector $w=(d,a)$ and $r\ge1$. We call $r$ the mode.

For example the ray $(1,2)$ pairs degrees $1$ and $2$, then
$2$ and $4$, and so on. All these pairs give powers of the same
ratio $\mathsf Y^2/\mathsf X$.

The spaces $V,W$ stay fixed but the polynomial coordinates
depend on the ray. We have specified only their degrees so far.
Each ray will supply its own multiplication and differentiation
operators, from which we shall recover the coordinates.

We seek changes of basis, one per ray with $d,a>0$, carrying $T$
to $NT'N^{-1}$. We cross just these rays, from larger slopes to
smaller. A cut divides them into high rays already crossed and
low rays still to come. At a positive rational slope $\mu$ the two
intermediate matrices $J_\mu,J_\mu^-$ differ in where we put the
ray of slope $\mu$, low for $J_\mu$ and high for $J_\mu^-$. For instance, the two cuts at slope
one differ as follows.
\begin{center}
\begin{tikzpicture}[x=1cm,y=.55cm,font=\small,>=Stealth]
\foreach \y/\lab/\cut in {2/{J_1}/4.75,0/{J_1^-}/3.25}{
 \node[left] at (-2.94,\y) {$\lab$};
 \draw[->] (-2.85,\y)--(9.35,\y);
 \draw[thick,blue!65!black] (\cut,\y-.48)--(\cut,\y+.48);
 \foreach \x/\w in {-2.1/{(1,-1)},-.55/{(1,0)},1/{(2,1)},4/{(1,1)},7/{(1,2)},8.65/{(0,1)}}{
    \fill (\x,\y) circle (1.45pt);
    \node[above] at (\x,\y) {$\w$};}
 \node[below] at (.45,\y) {low};
 \node[below] at (6.1,\y) {high};
}
\end{tikzpicture}
\end{center}
The products defining the matrices also contain rays outside
the open quadrant. The rays of nonpositive slope, such as
$(1,-1)$ and $(1,0)$, stay low even at the last cut. The vertical
ray $(0,1)$ is high throughout and is alone on that side at the
first cut. We require
\begin{equation}\label{required}
                 J_{\rm v}=T,\qquad J_0=NT'N^{-1}.
\end{equation}
We shall define $J_\mu$ in \eqref{J} and construct the polynomial
coordinates just after \eqref{primitive}. First we derive the
substitution from two properties at a single ray.

Fix $d,a>0$, $\mu=a/d$ and one mode $r$. In the preceding triangular
matrices replace $c,s$ by $C_0=c^{dr},\Sigma=s^{ar}$, respectively.
Thus
\[
 \rho=\sqrt\Sigma,\quad \beta=(1-\Sigma)/\rho,\quad
 \gamma=\rho(C_0-1),\quad
 M=\begin{pmatrix}1&0\\-\gamma&1\end{pmatrix},\qquad
 E=M^--M=\begin{pmatrix}0&\beta\\\gamma&0\end{pmatrix}.
\]
In general $M$ and $E$ are arrays of coefficients. We make no
assumption that $J=J_\mu$ preserves a space of dimension two.

For this mode let $A_1,A_2$ act by multiplication by two variables
and $l_1,l_2$ by the corresponding derivatives. The variables raise
the first and second degrees by $dr$ and $ar$, respectively. The pairs for
different modes of this ray commute. For one mode the coefficient
space is $\ker l_1\cap\ker l_2$. It still contains all polynomials
in the other modes of the same ray applied to the vacuum. For a column
$v$ and a row $h$ put $A_v=\sum v_iA_i$, $l_h=\sum h_i l_i$.
We allow a matrix to take a polynomial to a series in the degree
completion $\prod_{n\ge0}(V\otimes W)_n$.

\smallskip
\noindent\emph{Which operations pass through the cut?}
The first property consists of the two equations
\begin{equation}\label{directions}
 JA_\eta=A_{M\eta}J,\qquad l_\xi J=Jl_{\xi M},
 \qquad \eta=\binom{1}{-\rho},\quad \xi=(C_0-1,\beta).
\end{equation}
For example, the first says that multiplying the input by
$A_1-\rho A_2$ has the same effect as multiplying the output by
$A_1-C_0\rho A_2$. Here $\xi M=(\Sigma(C_0-1),\beta)$.

\smallskip
\noindent\emph{What changes when the ray moves?}
One may remove an occurrence of the second variable from the input
and supply the first on the output, with weight $\beta$. The reverse
choice has weight $\gamma$. For $b$ killed by both derivatives,
the four choices on $A_1A_2 b$ give
\[
 J(A_1A_2 b)+\beta A_1 J(A_1 b)+\gamma A_2 J(A_2 b)
             +\beta\gamma A_1A_2 J(b).
\]
In the last term both removals precede $J$ and both multiplications
follow it. In particular $J(b)$ can involve either variable.

To sum over the choices for arbitrary powers, put
$D_{ij}(X)=A_i X l_j$ for any matrix $X$. The four operations
commute, since the multiplications commute among themselves and
so do the derivatives. For a two-by-two array of scalars $B=(B_{ij})$ set
\[
 \mathcal T_B(X)=\exp\Big(\sum_{i,j} B_{ij}D_{ij}\Big)(X).
\]
For example, differentiating a power gives the binomial formula
\[
 \mathcal T_B(X)(A_v^n b)=
       \sum_{j=0}^n\binom{n}{j} A_{Bv}^j X(A_v^{n-j}b).
\]
Such powers span by polarization. The second property of the cut is
\begin{equation}\label{insert}
             J_\mu^-=\Big(\prod_{r\ge1}\mathcal T_{E_r}^{(r)}\Big)(J_\mu).
\end{equation}
Here the superscript selects the variables of mode $r$ and $E_r$
is the array $E$ for that mode. It takes all modes to move a ray.

\subsection{From two variables to arbitrary powers}\label{sec:powers}

Suppose \eqref{directions} holds. Let $\Gamma(g)$ substitute
$A_v\mapsto A_{gv}$, fixing the coefficients in $\ker l_1\cap\ker l_2$.
We seek a substitution on each side of $J$ which effects the change
$\mathcal T_E$ for this mode. The grading conjugates the substitution
on the input by $\diag(1,u)$, where $u=\mathsf Y^{ar}/\mathsf X^{dr}$.
For now work over the rational function field in $u$.

The rank-one correction in \eqref{firstsub} suggests trying
\[
 g=I+\tau\binom{u}{-\rho}\xi,\qquad
 \widehat g=\diag(1,u)\,g\,\diag(1,u)^{-1}
            =I+\eta\,\tau\big(u(C_0-1),\beta\big).
\]
The row space of $g-I$ and column space of $\widehat g-I$ for $\tau\ne0$ give
the two directions in \eqref{directions}. To see why these suffice,
apply the binomial theorem to a rank-one substitution.
\[
          \Gamma(I+v h)=\sum_{j\ge0} A_v^j l_h^j/j!.
\]
Indeed on $A_w^n b$ this replaces $A_w$ by $A_w+(h w)A_v$.
In $J\Gamma(\widehat g)$ pass the powers of $A_\eta$ to the
left of $J$. In $\Gamma(g)J$ pass the powers of $l_\xi$ to its
right. We obtain, respectively,
\[
 J\Gamma(\widehat g)=\mathcal T_{M(\widehat g-I)}(J),
 \qquad \Gamma(g)J=\mathcal T_{(g-I)M}(J).
\]
The input derivatives have bounded order on a polynomial. On
the output, $j$ multiplications raise total degree by at least
$j r\min(d,a)$, so a fixed row sees a finite sum even for an
infinite output of $J$.

Applying $\Gamma(g)$ after inserting a column $v$ replaces that
column by $gv$. Since successive insertions add their arrays,
\[
 \Gamma(g)\mathcal T_E(J)=\mathcal T_{gE}(\Gamma(g)J)
                          =\mathcal T_{gE+(g-I)M}(J).
\]
Thus it suffices that
\[
 M(\widehat g-I)=gE+(g-I)M,
 \qquad\text{or equivalently}\qquad M\widehat g=gM^- .
\]
We have recovered the two-state equation \eqref{firstsub} on
arbitrary powers. Multiplication gives
$gM^--M\widehat g=(1-\tau(1-C_0u))E$. Taking $\tau=1/(1-C_0u)$
therefore gives
\begin{equation}\label{g}
 g=\frac1{1-C_0u}
 \begin{pmatrix}1-u&u\beta\\-\rho(C_0-1)&\Sigma-C_0u\end{pmatrix},
 \qquad J\Gamma(\widehat g)=\Gamma(g)\mathcal T_E(J).
\end{equation}
Its determinant is $(\Sigma-u)/(1-C_0u)$. Both substitutions and
their inverses are regular at zero and infinity. The insertion
$\mathcal T_E$ is independent of $u$.

For instance, take the ray $(1,2)$ in mode one. Now
$u=\varepsilon y^2/x$. The coefficient of the degree-two variable
in the image of the degree-one variable is $-s(c-1)/(1-cu)$.
In the other direction it is $u(s^{-1}-s)/(1-cu)$. Thus we can
increase the degree at order zero, but returning costs a power of
$\varepsilon$. This is how the substitution escapes the obstruction
for the word $HHD$.

Can we realize \eqref{directions} and \eqref{insert} on the
\emph{same} matrices with the ends \eqref{required}? We construct
the matrices in the rest of this section. To see first how they
give $S$, one can take these identities as given for
Lemma~\ref{cross}. For Lemma~\ref{gap} one also needs the
factorization of $J$ in \eqref{J} and the degree bounds following
it. We recall the relevant factors at the start of \S\ref{sec:interval}.

\subsection{The Hall algebra and its ordering}\label{sec:hall}
What action do we need on the two partitions? The horizontal
axis should change the slice in $V$ and act diagonally on the
second label. The vertical axis should change the second label
and act diagonally on the slice. We use the graded dual $W^*$
for the second label and transpose back to $W$ at the end.

Here is the effect of an edge $(n,h)$ of the $R$-matrix on the
sizes of the two labels, before this transpose. The cut is at
slope $\mu$.
\[
\begin{array}{c|cc}
 &V&W^*\\ \hline
 \text{low (slope }\le\mu\text{)}&-n&-h\\
 \text{high (slope }>\mu\text{)}& n& h
\end{array}
\]
For instance the edge $(1,1)$ on the low side removes a box from
each label. Transposition exchanges input and output for the second
label alone. The term then removes a box from the slice and adds
one to the second partition. Moving the edge to the high side
reverses the transfer. We verify the degree changes below and give
the two actions on the axes in \eqref{axes}.

Moving a whole ray across the cut will give \eqref{insert}.
To prove \eqref{directions} we must also pass a multiplication and
a derivative through the two products. The coproduct of a generator
on the ray usually has many terms. How can just two survive?

We work over $\kk=\QQ(s^{1/2},c^{1/2})$. Denote by $P_v$ the elliptic Hall generators of the quantum toroidal algebra of $\gl_1$, in the conventions of \cite[\S3]{negr} with $(q_1,q_2,q_3)=(p,s^{-1},c^{-1})$. The letter $P$ with a lattice subscript always denotes a toroidal generator. The positive lattice half consists of $(n,h)$ with $n>0$, together with $(0,h)$ for $h>0$. Its ordering by slope includes the vertical ray at $+\infty$. Put $\{t\}_k=t^{k/2}-t^{-k/2}$ and
\[
        z_k=-k\{p\}_k\{s\}_k/\{c\}_k .
\]
For a primitive positive vector $v$ the canonical tensor of its ray and the central commutator in the double are
\begin{equation}\label{ray}
 R_v=\exp\sum_{k\ge1}P_{kv}\otimes P_{-kv}/z_k,\qquad
 [P_{kv},P_{-jv}]=\delta_{jk}z_k(\cw^{-kv}-\cw^{kv}).
\end{equation}
Here $\cw^{(n,h)}=\cw_1^n\cw_2^h$ is central. For a low ray
$P_{kv}$ acts on $W^*$ and $P_{-kv}$ on $V$, with a central
factor described below. For a high ray $P_{kv}$ acts on $V$ and
$P_{-kv}$ on $W^*$. The same $z_k$ occurs in the exponential and
the commutator, so it will cancel from the change of basis.

We recall the algebraic input with its conventions. The two Hall halves $\mathcal A,\mathcal B$ have a graded nondegenerate bialgebra pairing. Monomials attached to convex paths (products of $P_v$ in order of increasing slope) form orthogonal bases in opposite halves, with the same order on the negative generators $P_{-v}$. The canonical tensor, the sum of each basis element tensored
with its dual, is the product of \eqref{ray}, in order of increasing slope \cite[(3.27)--(3.34)]{negr}.
Here we use the tensor of the paired halves with centers set to one,
before the extra degree and center factors of the full universal
matrix. For $j$ copies of the same edge $kv$ the pairing is
$j!\,z_k^j$, as follows by pairing powers of primitive generators
in the quotient of the coproduct on that ray. We cite equation
numbers in the indicated preprint version of \cite{negr}. At a finite slope $\mu$ let $R_l,R_h$ denote the partial canonical tensors for slopes $\le\mu$ and $>\mu$ respectively. Use the same subscripts $l,h$ on $\mathcal A,\mathcal B$ for the
subalgebras spanned by paths on the indicated side. In the negative
half measure slopes before negating the edge vectors.
For a finite endpoint $v=(d,a)$ the degree cones for the low and high positive halves are generated by $v,(0,-1)$ and by $v,(0,1)$, respectively. On the negative halves use their negatives. Allow supports in finite translates of these closed cones when multiplying a fixed homogeneous element into a partial tensor.

\begin{center}
\begin{tikzpicture}[x=1cm,y=.71cm,>=Stealth,font=\small]
\fill[blue!5] (0,0)--(4,2)--(0,2)--cycle;
\draw[->] (-.15,0)--(4.7,0) node[right] {$n$};
\draw[->] (0,-.65)--(0,2.5) node[above] {$h$};
\draw[thick,blue!70!black,->] (0,0)--(4,2) node[right] {$v=(d,a)$ belongs to low};
\node at (1.1,1.45) {high};\node at (3.2,.6) {low};
\end{tikzpicture}
\end{center}
Each cone just specified is pointed. A linear functional
strictly positive on a cone away from zero bounds the number of
lattice decompositions of a fixed degree into a fixed number of
terms in translates of the cone.

\smallskip\noindent\emph{Which factor tests which edge?}
Write $\Delta_0$ for the coproduct before central extension,
with $\Delta_0 x=\sum x_1\otimes x_2$. In our pairing the order
reverses when we multiply in the positive half. Thus for
$a,a'\in\mathcal A$ and $b,b'\in\mathcal B$,
\[
 \langle aa',b\rangle=\sum\langle a,b_2\rangle\langle a',b_1\rangle,
 \qquad
 \langle a,bb'\rangle=\sum\langle a_1,b\rangle\langle a_2,b'\rangle .
\]
In particular the last part $b'$ of a path tests the second
factor of $\Delta_0 a$.

Write $e_j=P_{1,j}$ and $f_j=P_{-1,j}$, so $e_0$ here is a
current generator, distinct from the vacuum vector. We use
\[
 \Delta_0 e_j=e_j\otimes1+\sum_{m\ge0}\psi_m\otimes e_{j-m},
 \qquad
 \Delta_0 f_j=1\otimes f_j+\sum_{m\ge0} f_{j+m}\otimes\psi_{-m}.
\]
For $j>0$ put $X_j=\prod_{i=1}^3(1-q_i^j)$ and
$h_{\pm j}=P_{0,\pm j}/(\{q_1\}_j\{q_2\}_j)$. These Cartan
generators are primitive for $\Delta_0$. Their series and the
pairings of the generators are
\[
 \sum_{m\ge0}\psi_{\pm m}v^m=\exp\sum_{j>0}X_j h_{\pm j}v^j/j,
 \qquad
 \langle e_i,f_j\rangle=\delta_{i+j,0}z_1,\qquad
 \langle h_i,h_{-j}\rangle=\delta_{ij}i/X_i ,
\]
with $i,j>0$ in the last formula \cite[(3.8)--(3.17)]{negr}.
The coproduct respects the defining relations of the positive half,
including the cubic relation \cite[Lem.~1.1]{fra}. Negating degrees
and reversing the coproduct gives the other half.

For example $e_1$ has degree $(1,1)$. It pairs to zero with
$f_0 h_{-1}$, the ordered path with horizontal edge followed by
vertical edge. In the other order we get
\[
 \langle e_1,h_{-1}f_0\rangle
   =\langle\psi_1,h_{-1}\rangle\langle e_0,f_0\rangle=z_1 .
\]
Indeed $\psi_1\otimes e_0$ is the only term of the coproduct
with the two required degrees.

In both current formulas the infinite tail goes up in the first
lattice degree and down in the second, parallel to the vertical axis.
Consequently for homogeneous $x$ of lattice degree $|x|$ the first
degrees of $\Delta_0 x$ lie in $S_x+\mathbb N(0,1)$ for some finite
set $S_x$, and the second in $|x|-S_x-\mathbb N(0,1)$. Indeed products
preserve this bound. We use the cone completions separately and
compose their evaluations by the entrywise bounds below.

We also need the strict slope bound for the coproduct. For a primitive vector $v=(d,a)$ of finite slope $\mu$, set $\ell(n,h)=an-dh$. Apart from its two endpoints, $\Delta_0 P_{kv}$ has first degree of negative $\ell$ and second degree of positive $\ell$. For example, at slope one the splitting
$(1,1)=(0,1)+(1,0)$ has signs $-,+$. The condition also excludes
$(2,2)=(1,1)+(1,1)$ in the coproduct of $P_{2,2}$. On its own
ray a power sum is primitive.

\smallskip
\noindent\emph{Proof of the strict bound.}
Test the component on a product $bb'$ in the negative half, with both factors nonempty. Each factor is a slope-ordered monomial.
The degree of $b'$ tests the negative of the second degree in the coproduct. The concatenation of the two monomials need not be ordered. Products within a slope interval stay in that interval by convex-path straightening in the Hall algebra \cite[\S\S5--6]{bs}. If $b'$ ends in a slope $>\mu$, factor out its last edge, straighten the preceding part and multiply within the high subalgebra. Every resulting path still has a high edge, so is orthogonal to $P_{kv}$. This excludes all $b'$ whose total slope exceeds $\mu$, including the vertical direction. At equality the surviving $b'$ must be pure ray monomials. The total slope of $b$ is then also $\mu$. A nonpure ordered $b$ starts with a slope $<\mu$, which persists by the same argument with the low subalgebra on the left. If both monomials are pure, their product has at least two ray edges and pairs to zero with the single edge $kv$. Nondegeneracy proves the bound. Reversing and negating the two degrees gives the negative-half bound. Geometrically the two cases express semistability and the primitivity of a power sum in the category of its own slope.

\subsection{The primitive coproduct at a cut}
For a primitive element $x$ the coproduct is $1\otimes x+x\otimes1$.
Our generator on the cut need not be primitive. The point of
Lemma~\ref{cut} is to recover this two-term formula, with a central
factor, at the two ends of the product.

Write $\Delta$ for the central extension of $\Delta_0$, and $\Delta^{\rm op}$ for its flip. On homogeneous tensors use
$\Omega(f\otimes g)=f\cw^{-|g|}\otimes g\cw^{-|f|}$ and $\Delta'=\Omega\Delta$. Sweedler subscripts throughout refer to
$\Delta_0$. The central extension puts $\cw^{|x_2|}$ on the first
leg for a positive root and $\cw^{|y_1|}$ on the second for a negative
one. Thus for $x\in\mathcal A$ and $y\in\mathcal B$,
\[
 \Delta'(x)=\sum x_1\otimes x_2\cw^{-|x_1|},
 \qquad \Delta'(y)=\sum y_1\cw^{-|y_2|}\otimes y_2 .
\]
In particular $\Omega\Delta^{\rm op}=(\Delta')^{21}$.

\begin{samepage}
\begin{lemma}\label{cut}
For $\delta=kv$ on the cut, put
\[
 U_+=1\otimes P_\delta+P_\delta\otimes\cw^{-\delta},
 \qquad U_-=P_{-\delta}\otimes1+\cw^\delta\otimes P_{-\delta}.
\]
For either sign we have
\[
 R_h\Delta'(P_{\pm\delta})=U_\pm R_h,\qquad
 R_l U_\pm=\Delta^{\rm op}(P_{\pm\delta})R_l .
\]
\end{lemma}
\end{samepage}

\begin{proof}
First see why the two identities belong together. Twist the low
identity by $\Omega$ and flip the high one. For $x=P_{\pm\delta}$
the common coproduct in the middle gives
\[
 R_h^{21}\Omega(R_l)\Omega(U_\pm)
 =R_h^{21}(\Delta' x)^{21}\Omega(R_l)
 =U_\pm^{21}R_h^{21}\Omega(R_l).
\]
The middle expression uses the full coproduct. At either end
only the two terms of $U_\pm$ remain.

Why does this give the differences in \eqref{directions}?
Evaluate $R_h^{21}\Omega(R_l)$ on $W^*\otimes V$ and interchange
the two factors. Call the resulting matrix on $V\otimes W^*$
$\mathcal J$. Transpose its second action to get
$J_\mu=\mathcal J^{\trp}$ on $V\otimes W$. For operators $a$ on
$V$ and $b$ on $W^*$, write $b^\dagger$ for the dual action on $W$. Then
\[
  \big(\mathcal J(a\otimes1)\big)^{\trp}=J_\mu(a\otimes1),
  \qquad
  \big(\mathcal J(1\otimes b)\big)^{\trp}=(1\otimes b^\dagger)J_\mu .
\]
Indeed on a summand $f\otimes g$ the first product retains $fa$,
whereas the second replaces $gb$ by $b^\dagger g^\dagger$.
Thus one term changes sides. Moving it back introduces the minus
sign. We compute the two coefficients in \S\ref{sec:directions}.

The high tensor discards every path with a low edge. The low
tensor does the reverse. Write $t=bb'$ with
$b\in\mathcal B_l$, $b'\in\mathcal B_h$. Such products span
$\mathcal B$ by the ordered basis theorem. Orthogonality shows
that contracting $t$ against $R_h$ and $R_l$ gives respectively
\[
              h(bb')=\epsilon(b)b',\qquad l(bb')=b\epsilon(b').
\]
The same projections act on $\mathcal A$. For the high identity
with positive root we shall move $b'$ to the far right of both
contractions and then test on $b$ alone. The low identity will
use the same calculation.

\smallskip
\noindent\emph{Which factors stay on their side of the cut?} At slope zero, for example,
\[
   \Delta_0 f_0=1\otimes f_0+\sum_{m\ge0}f_m\otimes\psi_{-m}.
\]
In the sum the first degree $(-1,m)$ has $\ell=-m$, so the first
factor stays low in the negative half. It lies on the cut only
for $m=0$. The second factor for $m>0$ is vertical.

For each subalgebra the table gives the factor and the test
on its signed lattice degree. The test must hold for every nonzero
degree of that factor in $\Delta_0$.
\[
\begin{array}{c|cccc}
 &\mathcal A_l&\mathcal A_h&\mathcal B_l&\mathcal B_h\\\hline
 \text{factor}&2&1&1&2\\
 \ell&\ge0&<0&\le0&>0
\end{array}
\]
For instance, the strict slope bound applied to a low positive
generator gives $\ell\ge0$ on its second factor. Products preserve
this inequality. Conversely a path with a high edge in the expansion
of a positive element is detected by pairing against the low and high
parts of its dual path. The second degree then has $\ell<0$. The same
argument with the first factor detects a low edge by a nonzero degree
with $\ell\ge0$. Reversing the coproduct and negating degrees gives
the two negative columns.

Let $\alpha,\beta,\gamma$ be the degrees in an iterated coproduct
of a low positive element. Coassociativity gives
$\ell(\gamma)\ge0$ even when we split the second factor last.
Hence this factor is itself low. This is the coideal property
$\Delta_0\mathcal A_l\subset\mathcal A\widehat\otimes\mathcal A_l$.
The other three columns work in the same way.

In the contractions below we shall pair one factor with the
generator on the cut and project the other to the low subalgebra.
Why does the projection leave that other factor unchanged? When the second factor
has degree $\delta$ on the ray, split its partner. Now
\[
  \gamma=\delta,\qquad
  \ell(\beta)=\ell(\beta+\gamma)\ge0,
\]
where the inequality follows by grouping the last two factors.
This is precisely the low test on the partner. For a low negative
element with first degree $-\delta$, split the second factor.
Then $\alpha=-\delta$ and $\ell(\beta)=\ell(\alpha+\beta)\le0$,
so the partner is again low.

\smallskip
\noindent\emph{The positive root.} Before reducing either cross pairing, the relation in the double is \cite[(2.3)--(2.6), (3.8)--(3.11)]{negr}
\begin{equation}\label{double}
 \sum a_1 b_1\cw^{-|b_2|}\langle a_2,b_2\rangle
  =\sum\langle a_1,b_1\rangle b_2a_2\cw^{-|a_1|}.
\end{equation}
For $x=P_\delta$, pairing the first legs of the proposed high identity with $t\in\mathcal B$ gives
\begin{align*}
 &\sum h(t_2)\langle x_1,t_1\rangle x_2\cw^{-|x_1|},\qquad
 xh(t)+\cw^{-\delta}\sum\langle x,t_2\rangle h(t_1).
\end{align*}
For a first check put the cut at slope zero and take the current
$x=P_{1,0}$ and $t=h_{-1}$. The only Cartan tail pairing with
$t$ has $\langle\psi_1,h_{-1}\rangle=1$. We get
\[
 h_{-1}P_{1,0}+\cw_2^{-1}P_{1,-1}=P_{1,0}h_{-1},
\]
as in \cite[(3.3)]{negr}. The high factor emerges on the right.

Write $F(t)$ for the first contraction. We want $F(bb')=F(b)b'$.
Start with the right side. The factor immediately to the left of
$b'$ is low, since $x_2\in\mathcal A_l$ and the center commutes.
For any such factor $a$ the double relation gives
\[
 a b'=\sum \langle a_1,b'_1\rangle b'_2 a_2\cw^{-|a_1|}.
\]
Indeed on the left of \eqref{double} the second factors
$a_2,b'_2$ have respectively nonnegative and strictly positive
$\ell$ in nonzero degree. Paired degrees must sum to zero. Only
the two counits remain. Write $\Delta_0 x_2=\sum x_{21}\otimes x_{22}$.
Then
\[
\begin{aligned}
 F(b)b'&=\sum h(b_2)\langle x_1,b_1\rangle
                    (x_2 b')\cw^{-|x_1|}\\
 &=\sum h(b_2)\langle x_1,b_1\rangle\langle x_{21},b'_1\rangle
                   b'_2x_{22}\cw^{-|x_1|-|x_{21}|}\\
 &=\sum h(b_2 b'_2)\langle x_1,b_1 b'_1\rangle x_2\cw^{-|x_1|}
   = F(bb').
\end{aligned}
\]
In the last line coassociativity lets us group the first two legs
of $x$ instead. Also $b'_2$ is high, so $h(b_2 b'_2)=h(b_2)b'_2$.
The second contraction at $bb'$ likewise ends in $b'$, since the
pairing of $x_2$ with $b'_2$ reduces to the counits.

At $b$ the first leg $b_1$ is low. A nonzero pairing with $x_1$ forces $\ell(|x_1|)\ge0$. Only the two primitive terms survive, giving $\epsilon(b)x+\cw^{-\delta}\langle x,b\rangle$ on both sides.

In the low identity the first tensor factors on both sides belong to $\mathcal A_l$ up to central factors. For $\Delta^{\rm op}(x)R_l$ this follows from the inclusion $x_2\in\mathcal A_l$. By orthogonality it suffices to test against $b\in\mathcal B_l$.
Contracting $\Delta^{\rm op}(x)R_l$ gives
\[
 \begin{aligned}
 \sum x_1 l(b_1)\cw^{|x_2|}\langle x_2,b_2\rangle
 &=\sum x_1 b_1\cw^{-|b_2|}\langle x_2,b_2\rangle\\
 &=\sum\langle x_1,b_1\rangle b_2 x_2\cw^{-|x_1|}\\
 &=b x+\cw^{-\delta}\sum\langle x,b_1\rangle b_2 .
 \end{aligned}
\]
First $b_1$ is low, and paired degrees add to zero. The second
equality is \eqref{double}. In the third, the strict bound again
leaves only the two endpoints. The last line is the contraction
of $R_l U_+$, since $l(b_2)=b_2$ when $b_1$ has degree $-\delta$
by the boundary calculation above.

\smallskip
\noindent\emph{The negative root.} For $y=P_{-\delta}$ pair the second legs with $t\in\mathcal A$. The high contractions are now
\[
 \sum h(t_1)y_1\cw^{-|y_2|}\langle t_2,y_2\rangle,\qquad
 y h(t)+\cw^\delta\sum\langle t_1,y\rangle h(t_2).
\]
The mixed relation in this order is $b a'=\sum a'_1 b_1\cw^{-|b_2|}\langle a'_2,b_2\rangle$ for low $b$ and high $a'$. This time the first factors of $a'$ and $b$ have strictly
negative and nonpositive $\ell$ in nonzero degree. Hence the
pairing on the right of \eqref{double} reduces to counits. Write $t=aa'$ in low--high order. In the first contraction,
expand $h(a_1 a'_1)=h(a_1)a'_1$ and reverse the legs in
the pairing with $a_2 a'_2$. This gives
\[
 \sum h(a_1)\big(a'_1 y_1 \cw^{-|y_2|}\langle a'_2,y_2\rangle\big)
       \cw^{-|y_3|}\langle a_2,y_3\rangle .
\]
Group the first two legs of $y$ as the coproduct of its low first
factor. The parentheses are the right side of the mixed relation
for that factor and $a'$. We obtain
\[
 \sum h(a_1)(y_1 a')\cw^{-|y_2|}\langle a_2,y_2\rangle .
\]
In the second contraction the
high first leg pairs trivially with $y$, again leaving $a'$ on the right. On a low $a$ the sign bound on $y_2$ leaves $\epsilon(a)y+\cw^\delta\langle a,y\rangle$. For the low identity, contracting $\Delta^{\rm op}(y)R_l$
against $a$ in the second leg gives
\[
 \sum\langle a_1,y_1\rangle y_2 a_2\cw^{-|a_1|}
   =\sum a_1 y_1\cw^{-|y_2|}\langle a_2,y_2\rangle
   =a y+\cw^\delta\sum a_1\langle a_2,y\rangle .
\]
The first equality is \eqref{double}, using $l(a_2)=a_2$.
In the second only the endpoints of $\Delta_0 y$ survive.
This is the contraction of $R_l U_-$ since $l(a_1)=a_1$ when
the second leg has degree $\delta$. Nondegeneracy proves all four equalities. The contractions are finite coefficientwise. The degree supports in either pointed cone have finite intersections with their translates reflected about a fixed degree.
For the coproducts, both first degrees have upward vertical tails.
When we pair them their degrees must sum to zero, so the two
nonnegative tail indices have fixed sum for each choice of starting
degrees. The same argument applies to the two downward tails
when we pair second degrees.
\end{proof}

\subsection{The coordinate axes in the two Fock modules}
To get the strip and the Cauchy operator in \eqref{T} we want
the horizontal axis to act by multiplication and differentiation
on $V$ and diagonally on the other space. We want the vertical
axis to do the reverse. The second label will initially occur as
an input where we want an output. We therefore use the restricted
graded dual $W^*=\bigoplus_j (W_j)^*$ for the second action.
The two axes are displayed together in \eqref{axes}.

We use the partition and polynomial realizations of a toroidal
Fock module.

For parameters $(q_1,q_2)=(p,t^{-1})$, put $Q=p/t$ and take spectral parameter one. On the partition module $F^\uparrow$ the centers are $(Q^{1/2},1)$. On the polynomial module $F^\to$ with power sums $b_r$ they are $(1,Q^{1/2})$. Three formulas of \cite[(4.3)--(4.13)]{negr} give the actions we need. First, $P_{0,\pm r}$ on the partition vector $\lambda$ has eigenvalue
\[
       \pm Q^{\mp r/2}\chi_\lambda(p^{\pm r},t^{\pm r}),\qquad
 \chi_\lambda(p,t)=1-(1-p)(1-t^{-1})\sum_{(i,\nu)\in\lambda}p^it^{-\nu}.
\]
The corner sum in the partition action has this form by taking finite differences of the indicator of the diagram along its two coordinates. Second, on the polynomial module $P_{0,-r}$ acts by $b_r$ and $P_{0,r}$ by $-r\{q_1\}_r\{q_2\}_r\,\partial/\partial b_r$. Third, we use rotation only on the two coordinate axes.
It identifies $P_{r,0}$ and $P_{0,r}$ on $F^\uparrow$ with
$P_{0,r}$ and $P_{-r,0}$ on $F^\to$ respectively for either sign
of $r$. Appendix~\ref{app:axis} checks the needed eigenvalues
directly on the polynomial representation. The partition vector goes to the modified Macdonald function $\widetilde H_\lambda[b;p^{-1},t]$. Under the change of variables
\[
                 b_r=D^r(1-t^{-r})p_r
\]
this vector is a nonzero scalar multiple of the monic $P_\lambda^{(p,t)}$. Indeed the defining plethysm of $\widetilde H_\lambda$ divides the alphabet by $1-t^{-1}$, leaving the integral form at $(p^{-1},t^{-1})$ on the alphabet $D Z$ \cite[(3)]{hai}. Simultaneous parameter inversion scales the Macdonald form by a constant on each homogeneous degree and hence preserves its monic orthogonal basis.

For $V$ take $t=s$. Pull the partition representation back by $P_v\mapsto P_{-v}$, $\cw^v\mapsto\cw^{-v}$. This negation is an algebra involution by the collinear and empty-triangle relations \cite[(3.18)--(3.19)]{negr}. Now apply the rotation just described. Use $D=s^{1/2}/\{s\}_1$. Then $b_r=\{s\}_r p_r/\{s\}_1^r$. Thus $P_{r,0}$ acts by multiplication by this power sum. The negative horizontal root acts by differentiation, and the original vertical roots are diagonal with indices reversed. A root of degree $(n,h)$ shifts polynomial degree by $n$.

For $W^*$ take the polynomial module at $t=c$, so its distinguished third parameter is $s^{-1}$. Transfer it to the algebra with third parameter $c^{-1}$ in \eqref{ray}. The isomorphism on a root of content $j=\gcd(n,h)>0$ is
\[
            P_{n,h}\longmapsto
       \frac{\{s\}_j}{\{c\}_j}\, \lambda_0^n P^{\,{\rm new}}_{n,h},
       \qquad \lambda_0=\frac1{p^{1/2}\{s\}_1}.
\]
Central elements are identified. To check the parameter permutation, omit the grading character $\lambda_0^n$. On a ray the coefficient $\{c\}_jP_{jv}/j$ in the defining exponential of the Hall elements $Q_{jv}$ goes to $\{s\}_jP^{\,{\rm new}}_{jv}/j$. Throughout, an empty triangle in \cite[(3.19)]{negr} has
no interior lattice point and at least one primitive edge.
For inputs of
contents $a,b>1$ and a primitive third edge, Pick's formula
would give determinant $a+b-1<ab$, impossible.
Thus at most one input is nonprimitive. If the product of the input contents is $j$, the product of their two multipliers is $\{s\}_j\{s\}_1/(\{c\}_j\{c\}_1)$. This is the ratio of the two triangle constants in \cite[(3.19)]{negr}. In the collinear commutator the ratio is the square of the root multiplier, as in \eqref{ray}. The inverse permutation gives the inverse map. Choose $D=s^{1/2}$, hence $b_r=s^{r/2}(1-c^{-r})p_r$. The vertical generators act by multiplication or differentiation and rotation identifies the horizontal ones with the partition corner sums. For example $P_{r,0}$ has eigenvalue
$-\lambda_0^r(\{s\}_r/\{c\}_r)s^{r/2}\chi_\lambda(p^{-r},c^{-r})$. On this module a root of degree $(n,h)$ shifts polynomial degree by $-h$.

The centers on $V,W^*$ are thus $(c^{-1/2},1)$ and $(1,s^{1/2})$. Use the Macdonald form to identify the polynomial model of $W^*$
with the graded dual. Denote the two actions by $P^V,P^\vee$.
Transposing $P^\vee$ gives $P^W=(P^\vee)^\dagger$ on $W$.
This is an antiaction, since $(AB)^\dagger=B^\dagger A^\dagger$.
A star on an alphabet continues to mean inversion of its monomials.
Put
\[
 a_r=\frac{1-c^r}{r(1-p^r)},\qquad a'_r=\frac{1-s^r}{r(1-p^r)},\qquad
 \partial_r=\frac{\partial}{\partial p_r}.
\]
The operators $B_r,B^*_r$ on $V$ have eigenvalues $p_r[\chi_\mu]/(s^r-1)$ and $p_r[\chi_\mu^*]/(1-s^{-r})$, with the alphabet of \eqref{alph}. Primes on $B$ exchange $s,c$ and put the diagonal action on $W$. In these terms the formulas above give
\begin{equation}\label{axes}
\renewcommand{\arraystretch}{1.5}
\begin{array}{c|cc}
 &V&W^*\\ \hline
 h_{-r}&s^r B_r/(1-p^r)&s^r p_r/(1-p^r)\\
 h_r&B^*_r/((1-p^{-r})s^r)&-s^{-r/2}\partial_r/(a_r(1-p^{-r})s^r)\\
 P_{r,0}&\{s\}_r p_r/\{s\}_1^r&
 -c^{-r}\{s\}_r B_r^{\prime *}/\{s\}_1^r\\
 P_{-r,0}&r\{p\}_r\{s\}_1^r\partial_r&
 c^r\{s\}_r\{s\}_1^r B'_r .
\end{array}
\end{equation}
For example the root $P_{0,-r}$ on the second space becomes $(s/c)^{r/2}\{s\}_r p_r$ after permutation and change of alphabet. Dividing by $\{p\}_r\{s^{-1}\}_r$ gives the entry for $h_{-r}$. The last two entries in that column are fixed by the Macdonald adjoint because they are diagonal.

\subsection{Transposing the second factor}\label{sec:directions}

There are two operations on a matrix here. Interchanging its tensor
factors exchanges the two labels. In dual bases, transposing the second
factor exchanges its input and output labels. In monic coordinates
the transpose also includes a ratio of squared Macdonald norms.
For example, multiplication by $p_r$ on the second space
transposes to $\partial_r/a_r$. Thus
the spaces on which our successive matrices act are
\[
 W^*\otimes V
 \ \xrightarrow{\ \text{interchange factors}\ }\ V\otimes W^*
 \ \xrightarrow{\ \text{transpose second action}\ }\ V\otimes W .
\]
More precisely, the arrows denote operations on matrices, taken
one graded block at a time. Write $t_2$ for the partial transpose
in either direction. For $X$ on $V\otimes W$,
\begin{equation}\label{orders}
 \big((a\otimes b)X^{t_2}(f\otimes h)\big)^{t_2}
   =(a\otimes h^\dagger)X(f\otimes b^\dagger).
\end{equation}
Indeed for $X=X_1\otimes X_2$ the first factor is $aX_1 f$ and
the second is $h^\dagger X_2 b^\dagger$. This also explains why
one cannot transpose the whole product in reverse order.

For a finite rational cut $\mu\ge0$ define
\begin{equation}\label{J}
       J_\mu^{\trp}
       =\fl\,\ev_{W^*\otimes V}\!
          \left(R_h^{21}\,\Omega(R_l)\right)\fl .
\end{equation}
Here $\fl$ interchanges the tensor factors. The product in
\eqref{J} is the one in the proof of Lemma~\ref{cut}, where the
two appearances of the middle coproduct agree. For $\mu>0$ define $J_\mu^-$ by placing
the ray of slope $\mu$ in $R_h$ instead of $R_l$. Define $J_{\rm v}$ by the same formula with $R_h=R_\infty$ the vertical factor, and with $R_l$ the product over finite slopes. These formulas prescribe sums over ordered paths. For a finite cut read each edge $(n,h)$ in the order $V\otimes W^*$ after
the flip. Its degree changes are
\[
\begin{array}{c|cc}
 & V & W^*\\ \hline
 \text{low}&-n&-h\\
 \text{high}& n& h
\end{array}
\]
The low part acts first. The high part can only increase degrees,
with the vertical edge leaving the first degree unchanged. For input and output of fixed degrees this bounds the total first coordinates of both paths. The upper slope bound on the low path bounds its second coordinate above, hence bounds that of the high path above by the fixed difference of $W^*$ degrees. The high path has nonnegative second coordinate, giving the other bound. Each path then has finitely many possibilities because its edges lie in a pointed cone with a fixed sum. At the vertical cut the nonvertical path has fixed first coordinate. Its edges of positive second coordinate act first on $W^*$ and their total second coordinate cannot exceed the input degree. The flipped vertical factor only raises $W^*$ degree, so the intermediate $W^*$ degree is bounded by the output. This also bounds the sum of the negative second coordinates of the nonvertical path. In this way all evaluations in \eqref{J} have finite entries, including at the vertical end.

\smallskip
\noindent\emph{The two directions.} For $w=(d,a)$ on a finite cut write $C_0=c^{dr}$ and $\Sigma=s^{ar}$ for mode $r$, and $P_\pm=P_{\pm rw}$. We allow $a=0$ for the moment. The two identities of
Lemma~\ref{cut} give
\begin{equation}\label{primitive}
\begin{split}
 J_\mu(P^V_+-\Sigma^{1/2}P^W_+)&=(P^V_+-C_0\Sigma^{1/2}P^W_+)J_\mu,\\
 J_\mu(P^V_--C_0^{-1/2}\Sigma^{-1}P^W_-)
     &=\Sigma^{-1}(P^V_--C_0^{-1/2}P^W_-)J_\mu .
\end{split}
\end{equation}
Indeed $R_h^{21}\Omega(R_l)$ carries $\Omega(U_\pm)$ to $U_\pm^{21}$. The complementary identity of Lemma~\ref{cut} first gives $(\Delta')^{21}$, and the high identity then gives $U_\pm^{21}$. Apply the two central characters and flip the factors. For instance with $y=P_{-rw}$, $\delta=rw$, the negative root gives
\[
 \Omega(U_-)=y\otimes\cw^\delta+\cw^{2\delta}\otimes y,
 \qquad U_-^{21}=1\otimes y+y\otimes\cw^\delta.
\]
The character $\cw^\delta$ acts by $\Sigma^{1/2}$ on $W^*$ and
$C_0^{-1/2}$ on $V$. Thus the second term of $\Omega(U_-)$ gives
$\Sigma P_-^V$ after the flip. Divide that equation by $\Sigma$.
Write $\mathcal J=J_\mu^{\trp}$ for the next calculation.
On $V\otimes W^*$, before partial transpose, the identities are
\[
\begin{aligned}
 \mathcal J(P^V_++C_0 \Sigma^{1/2}P^\vee_+)&=(P^V_++\Sigma^{1/2}P^\vee_+)\mathcal J,\\
 \mathcal J(P^V_-+C_0^{-1/2}\Sigma^{-1}P^\vee_-)
     &=(\Sigma^{-1}P^V_-+C_0^{-1/2}\Sigma^{-1}P^\vee_-)\mathcal J.
\end{aligned}
\]
By \eqref{orders}, $\mathcal J P_-^\vee$ becomes $P_-^W J_\mu$,
whereas $\mathcal J P_-^V$ becomes $J_\mu P_-^V$. Moving the former term
to the other side gives its minus sign in \eqref{primitive}.
In these manipulations the evaluated coproduct has bounded change in first degree and a lower bound on its change in second degree, since the remaining tail has positive vertical first degree before the flip. The preceding path bounds therefore also apply with the coproduct inserted between the two factors. This permits the two successive multiplications.

For a positive ray ($d,a>0$) take
\[
 A_1=P^V_+,\quad A_2=P^W_+,\qquad
 l_1=\frac{P^V_-}{z_r(C_0^{-1/2}-C_0^{1/2})},\quad
 l_2=\frac{P^W_-}{z_r(\Sigma^{-1/2}-\Sigma^{1/2})}.
\]
The first equation of \eqref{primitive} is the multiplication
identity in \eqref{directions}. Multiply the second by
$-\Sigma C_0^{1/2}/z_r$ to get
\[
 J_\mu\big(\Sigma(C_0-1)l_1+\beta l_2\big)
       =\big((C_0-1)l_1+\beta l_2\big)J_\mu .
\]
This gives the differentiation identity with the same $M$.

Indeed $[l_i,A_j]=\delta_{ij}$ by \eqref{ray}. On $V$ we have
interchanged the two roots in the commutator, while on $W$
transposition reverses the order once more. Distinct modes of
this ray commute. The operators $l_1,l_2$ lower the respective
degrees by $dr,ar$ and so are locally nilpotent. For a single
pair $[l,A]=1$ the operator $\pi=\sum_{j\ge0}(-A)^j l^j/j!$
projects to $\ker l$. The binomial theorem gives
$f=\sum_{j\ge0}A^j\pi l^j f/j!$, and applying $\pi l^i$ recovers
the coefficient of $A^i$ times $i!$. Applying this successively
to the commuting pairs gives the claimed polynomial coordinates.
In degree $n$ all modes with $r\min(d,a)>n$ already kill the
vector under differentiation. For a single mode the coefficient
space still contains the polynomials in all the other modes.

We can now check the rescaling in \eqref{firstsub}. For $w=(1,1)$
and $r=1$, put $b=\{p\}_1\{s\}_1$. The empty-triangle relation is
$[P_{1,0},P_{0,1}]=bP_{1,1}$. On $V$ the diagonal entry of
$P_{0,1}$ changes by $-b$ from the empty partition to one box,
and $P_{1,0}$ multiplies by $p_1$. On $W^*$ the diagonal entry of
$P_{1,0}$ changes by $-(1-p^{-1})$, while
$P_{0,1}=b s^{-3/2}\partial_1/(a_1(1-p^{-1}))$ by \eqref{axes}.
Hence $P_{1,1}^\vee p_1=s^{-3/2}/a_1$. Since
$p_1^\dagger=\partial_1/a_1$ on $W$, the two creation vectors are
\[
 A_1 e_0=P_{(1)}\otimes1,\qquad
 A_2 e_0=s^{-3/2}1\otimes P_{(1)} .
\]

\smallskip
\noindent\emph{Moving the factor.}
The ray at the cut is last in the low product. To put it first
in the high product we must remove one factor on the right of
$J_\mu^{t_2}$ and insert another on the left. For each mode set
\begin{equation}\label{factors}
 F_r=\exp\!\left(\frac{P_+^V\otimes P_-^\vee}{z_r}\right),
 \qquad Q_r=\exp\!\left(
 \frac{\sqrt{C_0\Sigma}\,P_-^V\otimes P_+^\vee}{z_r}\right).
\end{equation}
Indeed the twist of $P_{rw}\otimes P_{-rw}$ multiplies the
first factor by $\cw^{rw}$ on $W^*$ and the second by
$\cw^{-rw}$ on $V$, giving $\sqrt\Sigma$ and $\sqrt{C_0}$.
The high product is untwisted. Thus \eqref{J} gives
\[
 (J_\mu^-)^{t_2}=\Big(\prod_r F_r\Big)J_\mu^{t_2}
                              \Big(\prod_r Q_r^{-1}\Big).
\]
These products are entrywise finite. The left factors raise
both degrees, the right factors lower both, and the intervening
matrix has the bounds proved after \eqref{J}.

By \eqref{orders} the linear term on the left becomes
$A_1J_\mu P_-^W/z_r=\beta A_1J_\mu l_2$. The linear term
from the inverse on the right becomes
$-\sqrt{C_0\Sigma}\, A_2 J_\mu P_-^V/z_r=\gamma A_2J_\mu l_1$.
More generally the terms of orders $i,j$ in the two exponentials
of this mode give
\[
 \frac{\beta^i\gamma^j}{i!j!}\,
       A_1^i A_2^j J_\mu l_2^i l_1^j .
\]
In particular the two choices on different inputs can occur
together, as in the example of $A_1A_2 b$. Summing over the two
orders and over the modes proves \eqref{insert}.

\subsection{The two vacuum projections}
We know how the matrix changes. Why should we find the
strip weights of \eqref{T} at the two ends? Each time we fix a pair
of partition labels in one space and project to the empty partition
in the other. This determines the scalar in every block at once.
\begin{proposition}\label{ends}
              $J_{\rm v}=T$ and $J_0=N T' N^{-1}$.
\end{proposition}
\begin{proof}
At the vertical end the Cartan equations, for $J_{\rm v}$ on $V\otimes W$, are
\begin{equation}\label{vert}
 J_{\rm v}(\partial_r-a_r B_r)=(\partial_r-a_r B_r)J_{\rm v},
 \qquad J_{\rm v}(p_r+B^*_r)=(p_r+s^r B^*_r)J_{\rm v}.
\end{equation}
Here $p_r,\partial_r$ act on $W$.

For fixed first labels these equations leave one number
undetermined, the entry between empty second labels. We first
derive the equations and then find all these numbers at once.  Write $R_f$ for the finite-slope product. Finite-slope monomials span the halves generated by the currents alone. Each nonvertical root is obtained from rank-one currents by the empty-triangle recursion, and straightening a finite word in rank-one currents stays between its extreme slopes. The subscripts of the degree operators always name the spaces.
$N_1$ measures the degree on $V$, $N_2$ that on $W$ or $W^*$,
even in reversed order. On $W^*\otimes V$, $\Omega(R_f)$ is $G\ev(R_f)G^{-1}$ with $G=s^{-N_2/2}c^{-N_1/2}$.

 Write $E,F$ for the subalgebras generated by the $e_j$ and the $f_j$ alone, whose canonical tensor is $R_f$. For each sign, the derivations $D_\pm e_j=e_{j\pm r}$ and $D'_\pm f_j=f_{j\pm r}$ are adjoint for their pairing. For the minus sign define $D_-$ on $E$ by contracting the first leg of $\Delta_0$ with $h_{-r}$. The other contraction vanishes on $E$, as is seen on $e_j$ from its coproduct. Primitivity of $h_{-r}$ extends both statements by the derivation rule. Since $\langle\psi_r,h_{-r}\rangle=1$, the first contraction sends $e_j$ to $e_{j-r}$. Pairing with a product in the opposite half now gives $\langle D_-a,b\rangle=\langle a,[h_{-r},b]\rangle$, as required. For the plus sign contract the second leg of $\Delta_0$ on $F$ with $h_r$. The first contraction vanishes there and $\langle h_r,\psi_{-r}\rangle=1$, giving $\langle [h_r,a],b\rangle=\langle a,D'_+b\rangle$. The two unit pairings follow from $\psi_{\pm}(v)=\exp(\sum_{j>0}X_jh_{\pm j}v^j/j)$ and $\langle h_j,h_{-j}\rangle=j/X_j$.

The passage to the canonical tensor requires some care. Already
in degree $(2,0)$ the paths $(1,-k),(1,k)$ for $k>0$ form an
infinite set. Fix a matrix entry $\phi$ on $W^*$ and the total
first coordinate of the path. For a finite-slope path $\gamma$
let $P_\gamma,P_{-\gamma}$ be its two ordered monomials and
$d_\gamma$ their pairing. We claim
\[
 \sum_\gamma \frac{\phi(D_\pm P_\gamma)}{d_\gamma}P_{-\gamma}
   =\sum_\gamma \frac{\phi(P_\gamma)}{d_\gamma}D'_\pm P_{-\gamma}.
\]
Both sides are finite. On the right the positive second coordinates
act first and are bounded in sum by the input degree of $\phi$,
and the negative ones in absolute sum by its output degree.
Every edge costs at least one in the first coordinate. On the left,
$D_+$ and $D_-$ act on this module by commutators with $h_r^\vee$ and
$-s^{r/2}h_{-r}^\vee$ respectively \cite[(3.3)]{negr}. Thus only
finitely many shifted matrix entries occur. Pairing with each
positive path now proves the claim by adjointness. The entry on $V$
fixes the first coordinate, and the flipped vertical exponential
is bounded by the output degree on $W^*$.

For example, let $R=\ev(R_f)$ on $W^*\otimes V$. The minus
derivations on the two factors are commutators with
$-s^{r/2}h_{-r}^\vee$ and $h_{-r}^V$, respectively. The multiplier
comes from $\cw_2^r$ on $W^*$, whereas $\cw_2^r$ on $V$ is one.
The identity just proved reads
\[
 [-s^{r/2}h_{-r}^\vee,R]=[h_{-r}^V,R].
\]
Thus $R$ commutes with $s^{r/2}h_{-r}^\vee+h_{-r}^V$.
Conjugating by $G$ removes $s^{r/2}$, since $h_{-r}^\vee$
raises degree by $r$ and $h_{-r}^V$ is diagonal.
For the plus sign $R$ commutes with $h_r^\vee+h_r^V$,
which becomes $s^{r/2}h_r^\vee+h_r^V$ after conjugation.

The remaining flipped vertical exponential is $\exp L$ for $L=\sum_{j>0} X_jh_{-j}^\vee\otimes h_j^V/j$. The negative combination commutes with $L$. For the positive one the first commutator is $(s^r-1)h_r^V$, and higher commutators vanish. Substituting the vertical actions in the resulting relations and flipping gives commutation of $J_{\rm v}^{\trp}$ with $B_r+p_r$, and
\[
 J_{\rm v}^{\trp}(B^*_r-\partial_r/a_r)
   =(s^r B^*_r-\partial_r/a_r)J_{\rm v}^{\trp}.
\]
Taking $\trp$, with $p_r^\dagger=\partial_r/a_r$, gives \eqref{vert}.

\smallskip
\noindent\emph{The missing scalar.} For fixed $V$ labels $\mu,\nu$, \eqref{vert} determines the operator on $W$ up to its empty-to-empty entry. In fact $[\partial_r,J_{\mu\nu}]=a_r p_r[v_0]J_{\mu\nu}$ and $J_{\mu\nu}p_r=(p_r+p_r[u_0])J_{\mu\nu}$. The first equations on $1$ give a scalar times $\Pi_c[Zv_0]$, and the second extend this to all polynomials. The missing scalar can be read without computing any other matrix entry. Project \eqref{J} between empty $W^*$ labels. The flipped vertical exponential contributes only its constant term, since all its other terms raise $W^*$ degree. Every remaining path must have total second coordinate zero. If it contains an edge with positive second coordinate, its rightmost edge has positive second coordinate and kills the incoming vacuum. Thus every surviving edge is horizontal.

The resulting block on $V$ is consequently a single horizontal exponential. By \eqref{axes} the vacuum eigenvalue of $P_{r,0}^\vee$ is $-\{s\}_r/(\{s\}_1^r(c^r-1))$. Multiplication by $r\{p\}_r\{s\}_1^r/z_r$ from the negative generator gives $c^{-r/2}$. Conjugating $\partial_r$ by $G$ supplies $c^{r/2}$. Hence the vacuum block is
\begin{equation}\label{translate}
          \exp\Big(\sum_{r\ge1}\partial_r\Big)f[Z]=f[Z+1].
\end{equation}
Its $(\mu,\nu)$ entry is $P_{\nu/\mu}[1]$. This gives exactly \eqref{T}.

For example take first labels $\varnothing,(1)$. The scalar
is the constant term of $p_1[Z+1]$, hence one. From \eqref{alph}
the two alphabets are $(1-p)/s$ and $s/p$. Thus the block on $W$ is
\[
 f[Z]\longmapsto\Pi_c[Z(1-p)/s]f[Z+s/p].
\]
Apply it to $1$. The coefficient of $p_1[Z]$ is
$\frac{1-c}{1-p}\frac{1-p}{s}=(1-c)/s$. Restoring the column
weight gives exactly the entry $a_0x$ of $H_1$ with which we began.

\smallskip
\noindent\emph{The other projection.} At slope zero put $\Sigma=1$ in \eqref{primitive}. By \eqref{axes} the equations become
\[
 J_0(p_r+c^{-r}B_r^{\prime *})=(p_r+B_r^{\prime *})J_0,\qquad
 [J_0,\partial_r-c^r a'_r B'_r]=0 ,
\]
where the power sums now act on $V$. These are \eqref{vert} for $T'$ conjugated by $N$, so again an empty block suffices, this time on $V$. In \eqref{J} the output vacuum on $V$ forces the high path to be vertical, and its input vacuum forces the low path to have no nonvertical edges. These are exactly the paths that survive the same projection at the vertical cut. From \eqref{T} the block is $K(0,s)$, translation by $s$ on $W$, with entries $s^{|\beta|-|\alpha|}P_{\beta/\alpha}^{(p,c)}[1]$. These are precisely the entries of $N T'N^{-1}$ on this block. The power-sum equations determine the remaining blocks as before.
\end{proof}

%% file: transport.tex
\section{Moving the cut}\label{sec:transport}

\subsection{One ray}\label{sec:oneray}
At a positive rational slope $\mu=a/d$ write $w=(d,a)$ with
$\gcd(d,a)=1$. Each mode $r$ supplies two polynomial generators
of degrees $dr,ar$. Let $\Gamma_w((g_r)_r)$ make the substitutions
\eqref{g} in these pairs, leaving the common kernel of their
derivatives fixed. Here $C_0=c^{dr}$, $\Sigma=s^{ar}$ and
$u=\mathsf Y^{ar}/\mathsf X^{dr}$ in mode $r$. Recall that
$\widehat g_r=\diag(1,u)g_r\diag(1,u)^{-1}$.
The ray is low in $J=J_\mu$ and high in $J^-=J_\mu^-$.

\begin{lemma}\label{cross}
Moving one ray across the cut gives
\[
 J\,\Gamma_w((\widehat g_r)_r)=\Gamma_w((g_r)_r)\,J^- .
\]
The same formula holds with $g_r,\widehat g_r$ evaluated at $u=0$ or at $u=\infty$.
\end{lemma}

\begin{proof}
In mode $r$ the two identities \eqref{directions} give, by the
polynomial calculation \eqref{g},
\[
 \mathcal T_{E_r}^{(r)}(J)=\Gamma(g_r)^{-1}J\Gamma(\widehat g_r).
\]
An insertion in any other mode commutes with these substitutions
on the left and right, since it uses different variables and
derivatives. Hence on a finite set of modes the insertions on
the original $J$ equal the corresponding products of substitutions
on its two sides. This uses no invariance of a kernel under $J$.

To pass to all modes take a monomial with a homogeneous coefficient
of degree $b$ in the common kernel. Let $k_r$ count its factors
of mode $r$ in the two variables together, and put $t=\sum_r r k_r$.
Every substitution and its inverse preserve $b$ and the $k_r$.
Every intermediate total degree therefore lies between
\[
                 b+\min(d,a)t\qquad\text{and}\qquad b+\max(d,a)t .
\]
A fixed row or column of degree $n$ sees only modes
$r\le n/\min(d,a)$ on its side of $J$. Thus both products
stabilize entrywise. The insertions over the whole ray give $J^-$
by \eqref{insert}. The same reasoning applies at the two regular
limits of \eqref{g}.
\end{proof}

%% file: interval.tex
\subsection{A dense set of slopes}\label{sec:interval}

One cannot start at the vertical cut and move to the next rational slope.
Even if the product of the changes of basis converges, why should it
give the prescribed matrix at the other end? We first compare the two
matrices defined by \eqref{J} on opposite sides of an interval. This
comparison involves no choice of the parameters $u$.

We recall the part of \eqref{J} that is needed here. Transpose
the second action, interchanging the second input and output labels.
Then $J^{\trp}$ is an ordered product of the high factors $F$
on the left and the low factors $Q$ on the right. For a positive
ray $(d,a)$ these are the products over $r$ in \eqref{factors}.
A nonconstant term of $F_r$ raises the two degrees by a positive
multiple of $(rd,ra)$ and a nonconstant term of $Q_r$ lowers
them by such a multiple.

For example, an entry from $(1,0)$ to $(0,1)$ becomes an entry
from $(1,1)$ to $(0,0)$. Its input now has total degree two, yet
neither coordinate exceeds one. The only positive ray that can lower
both degrees of this input is $(1,1)$. This is
why we use a square to test the slopes.

Write $\Pi_{\le n}$ for projection onto total degrees at most $n$.
Recall that $J_\alpha$ places the ray of slope $\alpha$ in the low
factor, whereas $J_\alpha^-$ puts it in the high factor. Finite endpoints of intervals of slopes are understood to be rational.
At the vertical end we use $J_{\rm v}$, with the vertical ray always high.

\begin{lemma}\label{gap}
Suppose $0\le\delta<\alpha\le{\rm v}$ and that no primitive ray
$(d,a)$ in the open interval of slopes $(\delta,\alpha)$ has $\max(d,a)\le n$. Then
\[
 \Pi_{\le n}J_\delta\Pi_{\le n}
   =\Pi_{\le n}J_\alpha^-\Pi_{\le n}
\]
with $J_{\rm v}$ at the upper endpoint if $\alpha={\rm v}$.
\end{lemma}

\begin{proof}
Let $I=(\delta,\alpha)$ and take in increasing order the products $F_I$
and $Q_I$ of the two ray factors in \eqref{factors}, each taken over all modes.
In $Q_I$ take the positive exponent, so that removal uses its inverse.
Before partial transpose the two path sums have the form
\[
 (J_\alpha^-)^{\trp}=F_{\ge\alpha} Q_{\le\delta} Q_I,\qquad
 J_\delta^{\trp}=F_I F_{\ge\alpha} Q_{\le\delta}.
\]
Indeed, cutting a convex path at both boundaries puts each whole ray
in one of three pieces. Its coefficient is the product of the three
coefficients. In particular
\begin{equation}\label{interval}
 J_\delta^{\trp} Q_I=F_I (J_\alpha^-)^{\trp}.
\end{equation}
The same identity for $(\delta,\alpha]$ uses $J_\alpha$ at a finite
upper end. The paths in $F_I$ raise both degrees, and those of
$Q_I$ lower both. Their edges are bounded coordinatewise by the
output and input degrees respectively. The bounds for the remaining
paths were proved after \eqref{J}, so the identities hold entrywise.

Fix an entry of $J$ from bidegree $(i_1,i_2)$ to $(o_1,o_2)$.
In $J^{\trp}$ the input and output have
degrees $(i_1,o_2)$ and $(o_1,i_2)$. If $i_1+i_2,o_1+o_2\le n$, each
of these four numbers is at most $n$, though a new \emph{sum} can
exceed $n$. A nonconstant term of $F_I$ would require
$rd\le o_1$ and $ra\le i_2$ for some ray of $I$ and some $r\ge1$.
For $Q_I$ it would require $rd\le i_1$ and $ra\le o_2$.
Both are impossible. Thus only the two constant terms contribute to
this entry of \eqref{interval}. Transposing back proves the assertion.
\end{proof}

For $n=1$ the only positive ray in the square is $(1,1)$.
Applying the lemma on $(1,{\rm v})$ and $(0,1)$ identifies
the degree-one blocks of $J_1$ and $J_1^-$ with those of
$T$ and $NT'N^{-1}$, respectively. In the creation basis these
are the two triangular matrices of \S\ref{sec:triangles}.

\subsection{The ordered product}
Let $P$ be the product, in decreasing order of positive slopes, of the $\Gamma_w((g_r)_r)$, and set $\widehat P=L_0 P L_0^{-1}$. Indeed conjugation by $L_0$ acts in mode $r$ by $\diag(\mathsf{X}^{dr},\mathsf{Y}^{ar})$, giving $\widehat g$ in \eqref{g}. The product takes place over $\kk(x,y)[[\eps]]$, with $\mathsf{X}=\eps x$ and $\mathsf{Y}=\eps y$. On the diagonal ray $a=d$ the ratio in \eqref{g} is left as a rational function of $x,y$.

\begin{proposition}\label{ordered}
The two products and their inverses exist coefficientwise, preserve the vacuum and its dual, and satisfy
\begin{equation}\label{horizontal}
              T\widehat P=P\,N T'N^{-1}.
\end{equation}
\end{proposition}
\begin{proof}

For a ray above the diagonal put $u=0$ temporarily, and below the
diagonal put $u=\infty$. On the diagonal choose $0$ for now. These
choices give constant substitutions. By \eqref{g} an unhatted constant
can only raise total degree or leave it unchanged. A hatted constant
can only lower it or leave it unchanged. Moreover, on projection to
degrees at most $n$ both are the identity if $\max(d,a)>n$. For
example if $a>d$ and $a>n$, the second generator has degree $ar>n$.
In the unhatted matrix only that generator is rescaled and the extra
term in the image of the first is projected away. In the hatted
matrix the first generator is fixed. For $d>a$ the roles reverse.

It follows that the product of constants across \emph{any} interval
carries the upper cut to the lower one in the sense of
Lemma~\ref{cross}. Indeed, on degrees through $n$, list in decreasing
order the finitely many rays with $\max(d,a)\le n$ in the interval.
At a listed ray apply Lemma~\ref{cross} with the constant substitutions.
Between successive listed rays apply Lemma~\ref{gap}, including the
two outside gaps. Projection is legitimate here. In a product of
unhatted constants to the left of $J$, intermediate degrees are bounded
by the final row degree. In a product of hatted constants to its right
they are bounded by the initial column degree. Thus the identities
compose on the projected space. Let $n$ vary.

For the actual substitutions a path can leave this space and return.
The cost of the return is measured by $\eps$.
For a pair of partitions $i$ write $|i|$ for its total size. For a matrix on the left of a cut impose
\begin{equation}\label{bound}
       {\rm ord}_{\eps} M[i,j]\ge \max(0,|j|-|i|).
\end{equation}
For a matrix on the right impose the transposed bound. In a product of left matrices every decrease of total degree from column to row costs at least that decrease in $\eps$-order. Hence a path ending at row $i$, modulo $\eps^M$, visits only degrees $<|i|+M$. The right bound gives the same assertion starting from its column. In particular a product with a single unrestricted constant matrix in the middle is associative between left and right matrices satisfying these bounds.

When $a>d$, expand \eqref{g} at $u=0$, and when $a<d$, at $u=\infty$. For example, at a steep ray conversion of one second generator into a first lowers degree by $r(a-d)$, and the upper right entry of $g$ is divisible by $u$. At a shallow ray the lower left entry is divisible by $u^{-1}$. This proves \eqref{bound} for $g$ on every polynomial monomial. The inverse enjoys the same divisibilities. The hatted matrices give the transposed bound.

Take $n=\max(|i|,|j|)+M-1$ for the entry $[i,j]$ modulo $\eps^M$.
If $\min(d,a)>n$ even the full substitution is trivial there.
Otherwise, off the diagonal, the difference from the constant
substitution has order at least $|a-d|$. Thus we need only the rays
satisfying
\[
  \max(d,a)\le n \qquad\text{or}\qquad
  \min(d,a)\le n,\quad |a-d|<M .
\]
This list controls each individual ray substitution compressed to degrees through $n$,
so it can be larger than needed for one entry. For instance, on
degrees through four the ray $(4,5)$ has trivial constant projection.
Yet the coefficient of the degree-four generator in its own image is
$(1-u)/(1-C_0u)$, which differs from one already in order one.
Merely discarding all rays outside the square would miss that
coefficient of the compressed substitution.

Insert the rational substitutions on any finite list, using the
products of constants in its open gaps. Lemma~\ref{cross} and the
constant interval identities give
$J_{\rm v}\widehat P=PJ_0$ for these choices. Once the list includes
the indicated finite set, both sides have their final values at the
chosen entry and precision. The same bounds on reverse products of
inverses give both inverse identities by finite cancellation.
Every substitution fixes the vacuum. A vector of positive degree has
either a positive-degree kernel coefficient or a nonconstant monomial,
so it cannot acquire a vacuum term. Proposition~\ref{ends} now gives
\eqref{horizontal}.
\end{proof}

%% file: down.tex
\section{The downward step}\label{sec:down}

To obtain the second intertwining relation we have to reverse
a strip. Ordinary transpose already fails on one box. It sends
$P_{(1)}[1]=1$ to $1$, whereas $Q_{(1)}[1]=(1-s)/(1-p)$.
Even after weighting the transpose by the Macdonald norms,
the factor $k_0$ in $D$ still has to be explained.

Inversion of the parameters and the adjoint for the original Macdonald scalar products give a semilinear anti-automorphism $B\mapsto B^\ddagger$ of the matrices wherever their products exist. More explicitly let $b_i$ be the reciprocal squared norm of the monic basis vector $i$. Then $B^\ddagger[i,j]=(b_i/b_j)\iota(B[j,i])$, where $\iota$ sends $s^{1/2},c^{1/2}$ to their inverses. Thus the form in this formula is taken after inverting the matrix entries. The square of $\ddagger$ is conjugation by $k_0$, since the ratio $\iota(b_i)/b_i$ equals $c^{N_1(i)}s^{N_2(i)}$ by the Macdonald norm formula.

In particular $T_D=T^\ddagger$. To see this, the one-variable strip $P_{\mu/\nu}[1]$ is invariant under simultaneous parameter inversion, which multiplies the Macdonald form on each homogeneous degree by a scalar. The ratio of norms turns the transposed strip into $Q_{\mu/\nu}[1]$. On the second space $(p_r)^\dagger=\partial_r/a_r$ exchanges Cauchy multiplication and plethystic translation. Inverting a monomial in \eqref{alph} takes its dual.
The inverted Cauchy coefficient is $\iota(a_r)=s^r a_r$,
so the translation alphabet acquires a factor $s$. With the two
labels reversed, \eqref{alph} gives
\[
 u_0(\nu,\mu)^*=v_1(\mu,\nu),\qquad
 s\,v_0(\nu,\mu)^*=u_1(\mu,\nu).
\]
Thus the second operator in \eqref{T} has exactly the required
kernel $K(v_1,u_1)$. Parameter exchange commutes with this adjoint, so $(T')^\ddagger=T_D'$.

What should happen to the ratio $u$? After taking the adjoint
of \eqref{horizontal} we need the factor to the left of $T_D$ to
be $P^{-1}$. On each mode the substitution will acquire a transpose
and a diagonal conjugation, as we verify below. Its first diagonal
entry must therefore satisfy
\[
   \frac{1-u'}{1-u'/C_0}=\frac{\Sigma-C_0u}{\Sigma-u},
            \qquad\text{so}\qquad u'=\frac{C_0u}{\Sigma}.
\]
The same change of variables works for every ray. Extend the
adjoint to $\#$ by sending $\mathsf{X}$ to $\mathsf{X}/c$, $\mathsf{Y}$ to $\mathsf{Y}/s$, and leaving $\eps$ fixed. Denote its action on scalars by $\iota_1$, so $\iota_1(u)=C_0u/\Sigma$. Set $e=\diag(1-C_0,1-\Sigma)$. The ray adjoint in the normalized Fock modules is
\[
 A_i^\ddagger=\omega e_{ii}l_i,\qquad
 l_i^\ddagger=A_i/(\omega e_{ii}),\qquad
 \omega=(-1)^{dr+1}z_r/\{s\}_1^{2dr}.
\]
We give the ray calculation from \eqref{axes}. For $v=(n,h)$ in the closed first quadrant set
\[
 m_V(v)=-\left(\frac{-c^{1/2}}{\{s\}_1^2}\right)^n,\qquad
 m_W(v)=-\left(\frac{-1}{\{s\}_1^2}\right)^n s^{h/2}.
\]
On either space we claim $(P_v)^\ddagger=m(v)P_{-v}$. On the coordinate axes this follows directly from \eqref{axes}. Inversion exchanges the two corner alphabets and the adjoint of $p_r$ on the monic space at $(p,t)$ is $r(1-p^r)\partial_r/(1-t^r)$. For instance on the vertical axis of $V$ the eigenvalue $-c^{r/2}\chi_\lambda(p^{-r},s^{-r})$ becomes $-c^{-r/2}\chi_\lambda(p^r,s^r)$, giving multiplier $-1$.

For example, on $V$ the adjoint of the inverted multiplication
entry in \eqref{axes}, divided by the negative horizontal action,
has ratio $(-1)^{r+1}c^{r/2}/\{s\}_1^{2r}$. On $W$ take the ordinary
adjoint of the $W^*$ entries first. Its horizontal eigenvalues are
then merely inverted in the parameters, while the vertical
multiplication and differentiation are interchanged.

To reach an interior vector we use a Hall commutator. For a
nonprimitive vector it gives several terms. For example, the
parents $(1,0),(1,2)$ of $v=(2,2)$ give in the algebra
\[
 [P_{1,0},P_{1,2}]=-z_1Q_v,\qquad
 2Q_v=\{c\}_2P_{2,2}+\{c\}_1^2P_{1,1}^2 .
\]
Suppose the commutator has given $Q_v^\ddagger=-m(v)Q_{-v}$
and we already know the formula for $P_{1,1}$. Since
$m(1,1)^2=-m(v)$ and inversion changes the sign of $\{c\}_2$,
subtracting the square gives
\[
 -\{c\}_2 P_{2,2}^\ddagger
   =-m(v)\big(2Q_{-v}-\{c\}_1^2P_{-1,-1}^2\big)
   =-m(v)\{c\}_2P_{-2,-2}.
\]

In general write $v=jv_0$ with $v_0$ primitive. Choose
$v'$ coordinatewise between zero and $v_0$ with
$\det(v',v_0)=1$, and put $v''=jv_0-v'$. Both parents are primitive
because they have determinant $\pm1$ with $v_0$. Their
determinant is $j$. The triangle has no interior lattice point
by Pick's formula and both parents have smaller sum of coordinates.
The Hall commutators $[P_{\pm v'},P_{\pm v''}]$ are
$-z_1Q_{\pm v}$, where $Q_{\pm v}$ is the coefficient of $t^j$
in $\exp(\sum_{i\ge1}\{c\}_i P_{\pm iv_0}t^i/i)$.

Under adjunction the commutator reverses and $\iota(z_1)=-z_1$.
The sign of the antiaction on $W$ occurs on both sides and cancels.
The induction hypothesis on the parents gives
$Q_v^\ddagger=-m(v)Q_{-v}$, since $m(v')m(v'')=-m(v)$.
Each nonlinear monomial of length $a$ in the exponential acquires
$a$ signs from $\{c\}_i$ and the product of its multipliers is
$(-1)^{a-1}m(v)$. Subtracting all these terms leaves the
asserted formula for $P_v$.

The definitions of $l_i$ give the first adjoint formula, and squaring $\ddagger$ gives the second. For a rank-one substitution one has $\Gamma(1+v h)=\sum_{j\ge0} A_v^j l_h^j/j!$ by Taylor expansion. Adjunction of this formula yields
\[
        \Gamma(g)^\#=\Gamma(g^\flat),\qquad
        g^\flat=e^{-1}\iota_1(g)^{\mathsf T}e .
\]
Elementary rank-one substitutions generate the general linear group, and both operations reverse products. Put $d_0=\diag(1,C_0/\Sigma)$. Substituting $C_0^{-1},\Sigma^{-1},\rho^{-1},C_0u/\Sigma$ in \eqref{g} gives
\[
       \widehat g^\flat=g^{-1},\qquad
       g^\flat=(d_0\widehat g d_0^{-1})^{-1}.
\]
Conjugation by $k_0$ acts by $d_0$ on the substitutions, since it acts on the generators by the scalar multiple $\diag(C_0^{-1},\Sigma^{-1})$ of $d_0$. Reversing the ordered factors therefore gives $\widehat P^\#=P^{-1}$ and $P^\#=(k_0\widehat P k_0^{-1})^{-1}$. Transposition preserves the finite-entry bounds with their roles reversed. Applying $\#$ to \eqref{horizontal}, using $N^\#=N^{-1}$, and clearing inverses gives
\[
             T_D k_0\widehat P k_0^{-1}=P\,N T_D'N^{-1}.
\]

\begin{proof}[Proof of Theorem~\ref{simultaneous}]
Put $S=PN$. Since $L_0$ commutes with $N$ and $k_0$, the two
identities just established give
\[
 \begin{array}{lll}
 T\widehat P=PNT'N^{-1}&\Longrightarrow& HS=SH',\\
 T_D k_0\widehat P k_0^{-1}=PNT_D'N^{-1}&\Longrightarrow&DS=SD'.
 \end{array}
\]
The bound \eqref{bound} and the vacuum assertions for $P$ and $P^{-1}$
are unchanged by the diagonal factors $N^{\pm1}$. This proves the theorem.
\end{proof}

As a check, recover the block $U$ from the beginning of
\S\ref{sec:torus}. Only $(d,a,r)=(1,1,1)$ acts nontrivially
on this block at order zero. The two creation vectors were computed in
\S\ref{sec:directions}. Hence the block of $PN$ is
\[
 \diag(1,s^{-3/2})\,g(y/x)\,\diag(1,s^{3/2})\,\diag(c,s^{-1})=U.
\]
The diagonal slope thus accounts for the rational dependence
on $y/x$ that we found by solving the first two equations.

In the word $HHD$ we may now pass $S$ across the last letter,
then across both horizontal letters. The two intermediate degrees
need not be preserved. Only the empty labels at the ends have to
return to themselves, and that argument works for every diagram.
This completes the input to Theorem~\ref{local} and hence the comparison
of the two indices in Theorem~\ref{family}.

%% file: compact.tex
\section{The antidiagonal action and compact threefolds}\label{sec:compact}
The circle fixing $X'$ acts on the two normal lines of $C$ in $X$ with weights $+1$ and $-1$.
This antidiagonal action gives the local factors in a product formula for compact Calabi--Yau threefolds.
Indeed, let $D$ be a smooth projective curve of genus $h\ge0$ and $M$ a line bundle of degree $h-1$ on $D$.
For the antidiagonal action on $M\oplus(K_D\otimes M^{-1})$, the normalized equivariant Thom class at $m[D]$ defines a universal class $a_{h,m}$ \cite[\S2]{anti}.
Let $H_{\ZZ}$ denote the part of Pardon's integral algebra of semi-Fano one-cycles in first Chern number and virtual dimension zero \cite[\S\S2--3]{par}.
The $a_{h,m}$ for $h\ge0$ and $m\ge1$ freely generate $H_{\ZZ}$ \cite[Thm.~1.1]{gen}.

Let $Y$ be a smooth projective complex threefold with $K_Y\simeq\OO_Y$ and $H^1(Y,\OO_Y)=H^2(Y,\OO_Y)=0$.
Write $\Gamma_Y\subset H_2(Y;\ZZ)$ for the monoid of effective integral classes.
The characteristic function of the space of cycles of class $\beta$ defines $U_{Y,\beta}\in H_{\ZZ}$, with $U_{Y,0}=1$.
Put $A_h(z)=1+\sum_{m\ge1}a_{h,m}z^m$.
The geometric product formula \cite[Thm.~1.1]{prod}, in its integral form \cite[Thm.~1.2]{gen}, is
\[
 \sum_{\beta\in\Gamma_Y} U_{Y,\beta}Q^\beta
   =\prod_{\beta\in\Gamma_Y\setminus\{0\}}\prod_{h\ge0}
                  A_h(Q^\beta)^{n_{\beta,h}(Y)}
       \quad\text{in } H_{\ZZ}[[\Gamma_Y]],
\]
where the completion is by degree against an ample divisor.
The exponents are the signed multiplicities of genus-$h$ elementary clusters of core class $\beta$ as in \cite[Thm.~1.2]{gen}. They correspond to the elementary counts $e_{\beta,h}$ of Ionel and Parker, before the change of variables defining their BPS numbers \cite[\S\S3, 8]{ip}.
Only finitely many genera occur in each class.
Scaling both lines with weight one instead can give exponents with unbounded denominators on a single such threefold \cite[Thm.~1.2]{triples}.

In positive genus the circle defining $A_g$ on $X$ is the circle whose character $t$ records the shifted Euler characteristic on $X'$.
Theorem~\ref{family} compares indices over $B$.
It remains open whether this symmetry characterizes the balanced factors and whether it extends to a refinement of the compact product formula.

%% file: axis.tex
\appendix
\section{The normalization on the two axes}\label{app:axis}

We give a check of the two axis identities used in \eqref{axes}.
It permits use of the polynomial action alone. In particular we
will not need a convention for intertwining off-axis generators
on two different realizations of a Fock space.

Use the parameters of \S\ref{sec:torus}, with $Q=p/t$ and
$A_r=\{p\}_r\{t^{-1}\}_r$. For the rotation $R(n,h)=(-h,n)$ let
$\delta(v)$ be one if $v$ and $Rv$ are in different lattice halves,
zero otherwise. The substitution
\[
 \cw^v\longmapsto\cw^{Rv},\qquad
 P_v\longmapsto\cw^{\delta(v)Rv}P_{Rv}
\]
preserves the defining relations \cite[(3.18)--(3.19)]{negr}.
To check the central exponent of a triangle with positive determinant,
lift the arguments of $a,b$ so that
$\theta_a<\theta_{a+b}<\theta_b<\theta_a+\pi$. Write
$H(\theta)=\lceil(\theta-\pi/2)/\pi\rceil$ and $H_a=H(\theta_a)$.
The three possibilities $0,-b,a$ in the triangle relation give
the exponent
\[
 E(a,b)=(H_{a+b}-H_a)a+(H_{a+b}-H_b)b .
\]
Since $\delta(v)=H(\theta_v+\pi/2)-H_v$,
\[
 E(Ra,Rb)+\delta(a)Ra+\delta(b)Rb
   =R E(a,b)+\delta(a+b)R(a+b).
\]
Every monomial of a given degree in the ray exponential acquires
the same central factor. On opposite rays the factors cancel since
$\delta(-v)=\delta(v)$. This proves the assertion, with inverse
given by reversing the substitution.

Let $F$ be the polynomial action of \cite[(4.7)--(4.11)]{negr}
at spectral parameter one and $M$ its pullback by this rotation.
The extra factor in $F$ is $Q^{n\delta(v)/2}$, equal to one on
both axes. The centers on $M$ are $(Q^{1/2},1)$. Its two horizontal
actions are now multiplication and differentiation. We compute its
vertical eigenvalues independently.

Use $b_k=D^k(1-t^{-k})p_k$ as before. For $P^M_{0,1}=P^F_{-1,0}$
use the one-variable shuffle element $1$ and change variable to
$w=DQ^{1/2}z$ in \cite[(4.10)]{negr}. Up to $Q^{-1/2}$ this is
the constant term at zero of
\[
 \prod_{i=1}^N\frac{1-t^{-1}w x_i}{1-w x_i}
   \ f\bigl(p_k+(p^k-1)w^{-k}\bigr)_{k\ge1}.
\]
Here the notation means simultaneous substitution in the power
sums of $N$ variables. Take $N$ at least the degree of $f$.
Partial fractions give the value $t^{-N}f$ at infinity plus
the coefficients of $1/(1-wx_i)$. At $w=x_i^{-1}$ the substitution
replaces $x_i$ by $p x_i$. Thus the constant term is
\[
 t^{-N}f+(1-t^{-1})t^{1-N}D_N^1(p,t)f,
\]
where $D_N^1$ is the first Macdonald difference operator. On the
monic basis this has the simple eigenvalues
$t^{-N}+(1-t^{-1})\sum_i t^{1-i}p^{\lambda_i}=\chi_\lambda(p,t)$
\cite[Ch.~VI, \S\S3--4]{mac}. The other vertical operators on $M$
preserve degree and commute with this one, so are diagonal too.

For the remaining modes write $e_j,f_j,h_{\pm r}$ for their actions
on $M$. We have $f_0=b_1$ and $e_0=-A_1\partial_{b_1}$, where
$e_0$ here denotes the current. By Pieri, $f_0$ has a nonzero entry
on every addition of a box \cite[Ch.~VI, (6.24)]{mac}. For a box
in column $j$ and row $i$, now numbered from one, put
$x=p^{j-1}t^{1-i}$. The increment of $h_1=P^M_{0,1}/A_1$ is $-x$.
By \cite[(3.3)--(3.4)]{negr} the entry of $f_k$ is therefore
$x^k$ times that of $f_0$ for every integer $k$. On removing the
first box, the entry of $e_k$ is likewise that of $e_0$.
The currents $e_k,f_k$ change degree by $-1,+1$, respectively. Thus
$[e_i,f_j]$ on the vacuum is $-A_1$ for all $i,j$.

It follows from \cite[(3.7)]{negr} that the vacuum series for
$\psi_{\pm r}$ is $(1-Q^{\mp1}z)/(1-z)$. Taking its logarithm gives
vacuum eigenvalues $\pm Q^{\mp r/2}$ for $P^M_{0,\pm r}$. Finally
$[h_{\pm r},f_0]=\mp f_{\pm r}$ gives the increments
$\mp A_r x^{\pm r}$ of these eigenvalues on adding a box.
Summing from the empty partition proves
\[
 P^F_{\mp r,0} P_\lambda^{(p,t)}
   =\pm Q^{\mp r/2}\chi_\lambda(p^{\pm r},t^{\pm r})
            P_\lambda^{(p,t)} .
\]
This is exactly the corner alphabet used at the two ends of the cut.